\documentclass[11pt,a4paper]{article}
  \newcommand{\LevyConst}[1]{\mathcal A(d,-#1)}
  \newcommand{\RieszConst}[1]{\mathcal A(d,#1)}
  \newcommand{\BallConst}[1]{\mathcal B(d,#1)}
  \newcommand{\DiagConst}[1]{\mathcal C(d,#1)}
\usepackage[T1]{fontenc}
\usepackage[utf8]{inputenc}
\usepackage{lmodern}
\usepackage[numbers]{natbib}
\usepackage{amsmath,amssymb,amsthm,mathtools}
\usepackage{booktabs,longtable,array}
\usepackage{placeins}
\usepackage[colorlinks=true,linkcolor=blue,citecolor=blue,urlcolor=blue]{hyperref}
\allowdisplaybreaks[2]
\newtheorem{theorem}{Theorem}[section]
\newtheorem{lemma}[theorem]{Lemma}
\newtheorem{proposition}[theorem]{Proposition}
\newtheorem{corollary}[theorem]{Corollary}
\theoremstyle{remark}
\newtheorem{remark}[theorem]{Remark}
\newtheorem*{renewalremark}{Remark}
\newtheorem{example}[theorem]{Example}
\newcommand{\RR}{\mathbb R}
\newcommand{\PP}{\mathbb P}
\newcommand{\EE}{\mathbb E}
\newcommand{\LL}{\mathcal L}
\newcommand{\cA}{\mathcal A}
\newcommand{\cU}{\mathcal U}
\newcommand{\1}{\mathbf 1}

\DeclareMathOperator{\dist}{dist}
\title{Unimodal L\'evy processes:
heat kernels, potential kernels, exit times,
and survival probabilities}
\author{Krzysztof Bogdan\footnote{K.~Bogdan was supported in part by the National Science Centre,
Poland, under grant no.~2023/51/B/ST1/02209.}, Tomasz Grzywny\footnote{T.~Grzywny was supported in part by the National Science Centre,
Poland, under grant no.~2023/49/B/ST1/00678.}, and Micha\l{} Ryznar\footnote{M.~Ryznar was supported in part by the National Science Centre,
Poland, under grant no.~2023/49/B/ST1/03964.}}
\date{28 December 2026}
\begin{document}
\maketitle
\begin{abstract}
We survey estimates for heat kernels, potential kernels,
mean exit times, and survival probabilities of isotropic
unimodal L\'evy processes. We extend some of these results
and establish new estimates.

For heat kernels on the whole of $\mathbb R^d$, we review universal bounds,
two-sided estimates under weak scaling, and sharp asymptotics
under regular variation or de Haan conditions. Under suitable
smallness conditions, we also obtain off-diagonal upper and lower bounds
with a common exponential factor, allowing for a Gaussian component.

In dimensions $d\ge3$, we review bounds for the potential measure
of balls, and pointwise bounds and sharp asymptotics for
the whole-space Green function.

For processes with unbounded characteristic exponent, we obtain
two-sided estimates for short-time survival in sets which are
$C^{1,1}$ at a positive scale and for mean exit times from
bounded $C^{1,1}$ sets.
We also establish an upper bound on survival in the
complement of a closed ball in every dimension.
For $d\ge3$, we extend previous two-sided survival
estimates to processes without weak scaling, including estimates
for the probability of never hitting the ball. In the same dimensions,
we establish new two-sided short- and long-time survival estimates in annuli.
For thin annuli,
the lower bounds also hold in dimensions $d=1,2$.

\end{abstract}
\noindent\textbf{Keywords and phrases:} unimodal L\'evy process; heat kernel; Green function; potential measure; weak scaling; transition density; exit time; survival probability; renewal function; ladder process; barrier.\\
\noindent\textbf{MSC 2020 subject classifications:} 60G51, 60J35, 60J45, 60J50, 60J75.
\clearpage
{\small
\tableofcontents
}
\clearpage
\section{Introduction}
We review known estimates and present new results for isotropic
unimodal L\'evy processes. We first consider transition densities,
tail probabilities, and whole-space potential kernels.
We then turn to mean exit times and survival probabilities in
open sets, with particular focus on smooth sets.

The \emph{transition density} (or \emph{heat kernel}) describes the distribution of
the process at a fixed time and is the fundamental solution
of the associated evolution equation.
A basic example is the standard isotropic $\alpha$-stable process,
whose generator is the negative of the
\emph{fractional Laplacian} $(-\Delta)^{\alpha/2}$,
where $0<\alpha<2$.
The \emph{whole-space potential kernel}, obtained by integrating
the heat kernel over time, describes the expected occupation
measure of the process. For an open set $D$, the \emph{mean exit
time} describes how long the process stays in $D$ on average
before first leaving it, while the \emph{survival probability}
gives the probability that the process has not left $D$
by a given time.
These objects play an important role in the study of
parabolic and elliptic problems for local and nonlocal operators.
For instance, the mean exit time from a bounded open set, regarded as
a function of the starting point, is known as the \emph{torsion function}.
For applications of heat kernel estimates to semilinear parabolic equations,
see \cite{MR3057187} on front propagation and \cite{MR4860154} on global existence.

Explicit formulas are rarely available.
We therefore seek estimates in terms of more accessible quantities
associated with the process.

We use three auxiliary functions: $h$, $K$, and $V$.
Pruitt's \emph{concentration function} $h$ describes the mean
exit time from a ball of radius $r$ when the process
starts at its center: this time is comparable to $1/h(r)$.
$K(r)$ accounts for the Gaussian part
and jumps of size at most $r$, while $h(r)$ also includes the
intensity of jumps larger than $r$.
The function $K$ is useful in off-diagonal bounds
for transition densities.

The function $V$ arises naturally in the study of survival
in half-spaces, where the problem reduces to survival
of a one-dimensional projection on a half-line.
It is defined as the renewal function of the corresponding
\emph{ascending ladder-height process}.
The same function $V$ governs short-time survival in \emph{smooth sets},
by which we mean open sets that are $C^{1,1}$ at a positive scale.

The functions $h$ and $V$ are closely related.
A fundamental comparison, which follows from
\cite[Proposition~2.4]{MR3350043}, is
\[
    1/h(r)\asymp_d V(r)^2, \qquad r>0.
\]
Here and below, $\asymp_d$ denotes comparability with positive
constants depending only on the dimension $d$.

Alongside $h$, $K$, and $V$, we use the
\emph{characteristic exponent} (or \emph{L\'evy--Khintchine exponent})
$\psi$ of the process $X$,
defined by
\[
    \EE^0 e^{i\langle \xi,X_t\rangle}
    = e^{-t\psi(\xi)}.
\]
By isotropy, $\psi$ is radial, and we write $\psi(r)$
for its radial profile. For the standard isotropic
$\alpha$-stable process, $\psi(r)=r^\alpha$.
Weak scaling conditions on $\psi$ are inequalities of the form
\[
    c\lambda^\alpha\psi(r)
    \le \psi(\lambda r)
    \le C\lambda^\beta\psi(r),
\]
for some constants $c,C>0$, all $\lambda\ge1$ and $r$ in a specified range.
The two inequalities express \emph{weak lower scaling} with index $\alpha$
and \emph{weak upper scaling} with index $\beta$, respectively.

We say that $\psi$ is \emph{regularly varying}
at zero (or at infinity) with index $\alpha$ if
\[
    \lim_{r\to0}\frac{\psi(\lambda r)}{\psi(r)}
    =\lambda^\alpha,\qquad \lambda>0,
\]
with $r\to\infty$ in the case of regular variation
at infinity. For example, if $\psi$ is regularly varying at infinity
with index $\alpha$, then for each $\varepsilon>0$, Potter's bounds
\cite[Theorem~1.5.6(iii)]{MR898871} give weak lower and upper scaling
with indices $\alpha-\varepsilon$ and $\alpha+\varepsilon$, respectively,
for all sufficiently large $r$.

For whole-space heat kernels and potential kernels,
we review universal bounds, two-sided estimates
under \emph{weak scaling}, and sharp asymptotics under
regular variation or \emph{de Haan conditions}.
In some cases, the estimates also \emph{characterize} the
corresponding assumptions on the characteristic exponent.

Heat kernel estimates for jump processes have been studied by
both analytic and probabilistic methods. An early contribution
to the theory for processes with spatially varying jump intensities
was made by Chen and Kumagai \cite{MR2008600}, who established sharp
two-sided heat kernel estimates and a parabolic Harnack principle
for stable-like processes on $d$-sets.
See \cite{MR2443765,MR2806700} on weighted Poincar\'e inequalities,
\cite{MR2492992} on exit times, and \cite{KassmannWeidner2023} on
Aronson's method for nonlocal operators. For L\'evy-type processes
see \cite{MR2886383}, and for anisotropic L\'evy processes
see \cite{MR2794975}.

For the isotropic unimodal L\'evy processes considered here,
Fourier inversion can yield upper bounds directly in terms of
the characteristic exponent $\psi$ without first estimating the
L\'evy density pointwise \cite[Proposition~19]{MR3165234},
\cite[Proposition~3.2]{MR3570240}.
Radial monotonicity turns tail estimates into pointwise upper
bounds for transition densities.

Watanabe \cite{MR705619} characterized isotropic
unimodal L\'evy processes in terms of their characteristic
triplets. A starting point for quantitative estimates
is the concentration function $h$, introduced by
Pruitt \cite{MR632968} to study exit times and the running
maximum of $|X_t|$.
Universal upper bounds for transition densities and tails were
obtained in \cite{MR3165234}. The same paper showed that weak
lower and upper scaling of $\psi$ with indices strictly
between $0$ and $2$ are necessary and sufficient for two-sided
estimates of the transition density and the L\'evy density in terms of $\psi$.

By \cite[Proposition~19]{MR3165234}, if $\psi$ satisfies weak
lower scaling at infinity with a positive index, then
the transition density $p(t,x)$ satisfies
\[
    \sup_{x\in\RR^d}p(t,x)=p(t,0)\le C[h^{-1}(1/t)]^{-d},
    \qquad 0<t<T.
\]
Grzywny and Szczypkowski \cite[Theorem~3.1]{MR4140542}
characterized the corresponding supremum bound for general
L\'evy processes and showed that, in our setting, this scaling
condition is also necessary.

The restriction of the upper scaling index to values
below $2$ in the two-sided estimates of \cite{MR3165234} excludes processes
with nearly quadratic growth of the characteristic exponent.
Even for pure-jump processes, the accumulation of small
jumps may lead to Gaussian-type behavior of the
heat kernel. For subordinate Brownian motions,
Mimica \cite{MR3570240} obtained two-sided estimates
that account for both the jump and the Gaussian-type
contributions.

Another question concerns spatial regularity.
For a class of isotropic unimodal pure-jump L\'evy processes,
Kulczycki and Ryznar \cite{MR3413864} obtained gradient estimates
for transition densities and nonnegative harmonic functions.

Earlier work on one-dimensional geometric stable processes
gave explicit estimates for Green functions and Poisson
kernels of intervals and half-lines \cite{MR3007664}.
Grzywny and Kwa\'snicki \cite{MR3729529} obtained estimates for the
probability of hitting a ball, the whole-space potential kernel,
and the Green function of a ball. They also studied harmonic functions
and, under additional assumptions, established a boundary Harnack
inequality. Grzywny's earlier work \cite{MR3225805} provided a starting
point for the potential theory of general isotropic unimodal
L\'evy processes. He obtained estimates for the potential measure
and capacity of balls, and pointwise estimates for the potential
kernel under weak lower scaling of $\psi$.

Many of the preceding estimates determine the size
of the kernels up to multiplicative constants.
In the isotropic unimodal case, regular variation of $\psi$ can
yield asymptotic formulas with explicit constants.
For isotropic stable processes, the off-diagonal asymptotics of
the transition density are classical \cite[Theorem~2.1]{MR119247}.
For $\psi$ regularly varying with index $\alpha\in(0,2)$,
Cygan, Grzywny, and Trojan \cite{MR3646773} obtained
analogous formulas for transition and L\'evy densities,
as well as converse results. Their asymptotic formulas
for potential measures of balls and whole-space Green
functions in dimensions $d\ge3$ also cover the index $2$.

For transition densities, the indices $0$ and $2$
require separate treatment.
Kim and Mimica \cite{MR3811701} extended the asymptotic
analysis to index $2$, using both $\psi$ and its derivative.
For \emph{slowly varying} characteristic exponents,
Grzywny, Ryznar, and Trojan \cite{MR4039012} obtained
estimates and asymptotic formulas for transition
densities and Green functions, using de Haan conditions.
For $d\ge6$, they also proved converses to the Green function
asymptotics in \cite{MR3646773}.

In Sections~\ref{sec:density} and~\ref{sec:whole-green}, we review
these results, paying particular attention to the cases
$\alpha=0$ and $\alpha=2$.

In 2008, Chen, Kim, and Song \cite{MR2677618} obtained the first
sharp two-sided estimates for the Dirichlet heat kernel of the
fractional Laplacian in $C^{1,1}$ open sets. An extension to
$\kappa$-fat sets, including Lipschitz domains, was obtained
in \cite{MR2722789} using the boundary Harnack principle
\cite{MR1438304,MR2365478}.

In smooth sets, another direction of research concerned more
general isotropic unimodal L\'evy processes. Here the renewal
function $V$ from one-dimensional fluctuation theory
\cite{MR1875147,MR1406564} plays the role of $r\mapsto r^{\alpha/2}$
in the stable case. In \cite{MR3249349}, $V$ and spectral methods
were used to obtain two-sided estimates for survival probabilities
and Dirichlet heat kernels in bounded $C^{1,1}$ sets for all times.
Under global weak lower and upper scaling of $\psi$ with indices
strictly between $0$ and $2$, the comparison constants depend on the
geometry of the set only through the ratio of its diameter to its
$C^{1,1}$ scale.

The construction of \emph{barriers} using $V$ in \cite{MR3350043}
led to estimates for mean exit times in bounded smooth sets under
a regularity condition on $V'$, denoted by (H). Two-sided estimates
for short-time survival in smooth sets were obtained under global
weak lower and upper scaling of $\psi$ with indices
$0<\alpha\le\beta<2$. For two-sided survival estimates in the
complement of a closed ball, the additional assumption $\beta<d$
was imposed.

In the present paper, we prove that $V$ is \emph{log-concave}
for isotropic unimodal L\'evy processes with unbounded
characteristic exponent. Thus the regularity condition on $V'$
imposed in \cite{MR3350043} holds automatically.
We obtain two-sided estimates for mean exit times from bounded
$C^{1,1}$ sets, using a new barrier for the upper bound.
As in \cite{MR3350043}, we work directly with the quotients defining
Dynkin's characteristic operator. This avoids the need to verify
that our barriers belong to the domain of the generator.

Without assuming weak scaling, we also prove two-sided short-time
survival estimates in smooth sets and an upper survival bound in
the complement of a closed ball in every dimension.
For $d\ge3$, we obtain a matching lower bound and two-sided
estimates for the probability of never hitting the ball.
Balls and complements of closed balls are natural model sets for
the study of boundary behavior in smooth sets. Annuli combine both
geometries. We obtain short- and long-time upper bounds for survival
in annuli in every dimension and matching lower bounds for $d\ge3$.
For thin annuli, whose width does not exceed their inner radius,
the lower bounds also hold in dimensions $d=1,2$.
Our estimates allow a Gaussian component.
In general Lipschitz domains, the renewal function $V$ alone need
not capture the boundary decay of the survival probability.
For instance, even for isotropic stable processes, the rate of
decay near the vertex of a circular cone depends on its opening
angle \cite[Lemma~3]{MR2602155}.
For boundary regularity of the fractional heat equation, see
\cite{FernandezRealRosOton2016} for bounded $C^{1,1}$ domains
and \cite{ArmstrongBogdanRutkowski2025} for bounded Lipschitz open sets.

Survival probabilities also arise in the study of
\emph{conditioned processes}.
Chaumont and Doney \cite{MR2164035} constructed
one-dimensional L\'evy processes conditioned to stay positive.
Armstrong, Bogdan, Grzywny, Le\.{z}aj, and Wang
\cite[Theorem~1.1]{MR4635724} obtained \emph{Yaglom limits}
in Lipschitz cones. They assumed, in particular, that $\psi$ is
regularly varying at zero with index $\alpha\in(0,2)$.
The limiting law of the suitably rescaled $X_t$ given survival
up to time $t$ is the same as for the isotropic $\alpha$-stable process.

One of our main objects of study is the \emph{first exit time}
\[
    \tau_D=\inf\{t\ge0:X_t\notin D\}
\]
of $X$ from an open set $D$, with $\inf\emptyset=\infty$.
In Section~\ref{sec:exit}, we estimate $\EE^x\tau_D$ and
$\PP^x(\tau_D>t)$. Even sharp two-sided estimates need not imply
monotonicity or concavity of the survival probability as a function
of the starting point. For symmetric pure-jump unimodal L\'evy
processes with infinite L\'evy measure, Kulczycki \cite{Kulczycki2016}
proved that the survival probability in an interval is nonincreasing
with the distance from its center and concave on its middle half
(\emph{mid-concavity}). He obtained analogous results in the first
coordinate for cylinders $(-a,a)\times F$, where
$F\subset\RR^{d-1}$ is a bounded Lipschitz domain.

\subsection{Organization and new results}

We formulate our assumptions on the process mainly in terms of
its characteristic exponent $\psi$. This is particularly convenient
for subordinate Brownian motions, since $\psi$ often has a simple
form even when the L\'evy density does not.

Section~\ref{sec:prelim} introduces the main functions and notation.
Section~\ref{sec:density} deals with heat kernels,
Section~\ref{sec:whole-green} with whole-space potential kernels,
and Section~\ref{sec:exit} with exit times and survival probabilities.
Tables~\ref{tab:density-dictionary} and~\ref{tab:exit-survival}
summarize the main results of Sections~\ref{sec:density}
and~\ref{sec:exit}, respectively. We return to several of the examples
introduced in Section~\ref{sec:density} to illustrate the results of
Sections~\ref{sec:whole-green} and~\ref{sec:exit}.
The appendix contains auxiliary results and technical proofs.

We also present several new results.
We refine the off-diagonal bounds for transition densities without
assuming weak scaling. Our estimates also allow a Gaussian component.

Under suitable smallness conditions, the lower and upper bounds
for $p(t,x)$ in Theorem~\ref{th:heat-exp-tail} share an exponential
factor. This factor equals the probability that $X$ makes no jump
larger than $|x|$ by time $t$.

For processes with unbounded characteristic exponent, we use the
log-concavity of $V$ to estimate mean exit times from balls and
bounded $C^{1,1}$ sets. We also estimate short-time survival in smooth
sets and give exponential bounds for long-time survival in balls.
All these estimates are two-sided, with constants depending only
on the dimension and, where appropriate, the geometry of the set.

We also estimate survival probabilities in the complement of a closed
ball and in annuli. Our estimates for the moments $\EE^x\tau_D^p$
cover all $p>-1$ for balls and all $p>0$ for annuli.

\section{Preliminaries}\label{sec:prelim}

\subsection{Isotropic unimodal L\'evy processes}\label{sec:unimodal}
For $x\in\RR^d$ and $r>0$, we denote by $B(x,r)$
the open ball of radius $r$ centered at $x$.
We write $B_r=B(0,r)$.

Let $X=(X_t)_{t\ge0}$ be a L\'evy process in $\RR^d$.
We write $\PP^x$ and $\EE^x$ for probability and
expectation when the process starts at $x$, and
$p_t(A)=\PP^0(X_t\in A)$ for its distribution at time $t$.

A Borel measure $\mu$ on $\RR^d$ is called
\emph{isotropic unimodal} if
\begin{equation}\label{eq:unimodalmeasure}
    \mu(dx)=c\delta_0(dx)+f(|x|)\,dx,
\end{equation}
where $c\ge0$, $\delta_0$ is the Dirac measure at the origin,
and $f:(0,\infty)\to[0,\infty]$ is nonincreasing.
Thus, an atom at the origin is allowed.

We call $X$ an \emph{isotropic unimodal L\'evy process}
if $p_t$ is isotropic unimodal for every $t>0$. We refer to such
processes as unimodal, for short.

Watanabe characterized this class in terms of the
\emph{characteristic triplet} of the process.

\begin{proposition}[{\cite[p.~488, Proposition]{MR705619}}]\label{prop:Watanabe}
Let $X$ be a L\'evy process in $\RR^d$ with
characteristic triplet $(b,Q,\nu)$, where $b$ is the drift vector
corresponding to the truncation function $z\mapsto z\1_{\{|z|<1\}}$,
$Q$ is the covariance matrix of the Gaussian part at time one,
and $\nu$ is the L\'evy measure.
The following conditions are equivalent:
\begin{enumerate}
\item[\textup{(i)}] $X$ is isotropic unimodal.
\item[\textup{(ii)}] $b=0$, $Q=2aI_d$ for some $a\ge0$, and
the L\'evy measure is of the form
\begin{equation}\label{eq:radiallevy}
    \nu(dz)=\nu(z)\,dz=\nu(|z|)\,dz,\qquad z\ne0,
\end{equation}
where we use $\nu$ also for the density and its radial profile.
The latter, $\nu:(0,\infty)\to[0,\infty)$, is nonincreasing
and satisfies
\begin{equation}\label{eq:levyint}
    \int_{\RR^d}(1\wedge|z|^2)\nu(z)\,dz<\infty.
\end{equation}
\end{enumerate}
\end{proposition}

In particular, for a unimodal L\'evy process,
\begin{equation}\label{eq:LK}
    \EE^0 e^{i\langle\xi,X_t\rangle}=e^{-t\psi(\xi)},
    \qquad
    \psi(\xi)=a|\xi|^2+
    \int_{\RR^d}(1-\cos\langle\xi,z\rangle)\nu(z)\,dz.
\end{equation}
By isotropy, we may write $\psi(\xi)=\psi(|\xi|)$.
\begin{remark}\label{rem:atom}
If $a=0$ and $\nu(\RR^d)<\infty$, then $X$ is a \emph{compound
Poisson process}. For $t>0$, $p_t$ has an atom at zero of mass
$e^{-t\nu(\RR^d)}$. Its absolutely continuous part has a radially
nonincreasing density, which may be discontinuous away from the origin.

Otherwise, for every $t>0$, $p_t$ has a radially nonincreasing
\emph{transition density} $p(t,x)$, finite and continuous for $x\ne0$.
Indeed, if $a>0$, convolution with the Gaussian density yields a
bounded continuous density on $\RR^d$. If $a=0$ and $\nu(\RR^d)=\infty$,
see \cite[Lemma~2.5]{MR3413864}. We set
\[
    p(t,0)=\lim_{|x|\to0}p(t,x)\in(0,\infty].
   \tag*{$\square$}
\]
\end{remark}
Throughout the paper, unless stated otherwise,
$X$ is a unimodal L\'evy process in $\RR^d$
with unbounded characteristic exponent $\psi$.
Equivalently, $a>0$ or $\nu(\RR^d)=\infty$.

The \emph{infinitesimal generator} $\LL$ of $X$ is given for
$f\in C_c^\infty(\RR^d)$ by
\begin{equation}\label{eq:generator}
    \LL f(x)=a\Delta f(x)+
    \int_{\RR^d}\left[
    f(x+z)-f(x)-\1_{\{|z|<1\}}\nabla f(x)\cdot z
    \right]\nu(dz).
\end{equation}
In Fourier variables,
$\widehat{\LL f}=-\psi\widehat f$.
For the general theory of L\'evy processes, see Bertoin
\cite{MR1406564} and Sato \cite{MR1739520}. For the L\'evy--Khintchine
formula, see also Schilling, Song, and Vondra\v{c}ek \cite{MR2978140}.

\subsection{The renewal function}\label{sec:renewal}
The \emph{renewal function} $V$ can be specified
directly in terms of the characteristic exponent
$\psi$. For $\lambda>0$, set
\begin{equation}\label{eq:kappa}
    \kappa(\lambda)=\exp\left\{
    \frac1\pi\int_0^\infty
    \frac{\log\psi(\lambda u)}{1+u^2}\,du
    \right\}.
\end{equation}
With the normalization used in \cite[(2.14) and (2.17)]{MR3350043},
$V$ is the unique continuous function on $[0,\infty)$ satisfying
\begin{equation}\label{eq:Vlaplace}
    \int_0^\infty e^{-\lambda x}V(x)\,dx
    =\frac1{\lambda\kappa(\lambda)},\qquad \lambda>0.
\end{equation}

To explain the probabilistic meaning of $V$,
consider the one-dimensional projection
$Y_t=\langle X_t,e\rangle$, where $e$ is a unit vector.
By isotropy, the law of $Y$ does not depend on
the choice of $e$.

Let $M_t=\sup_{0\le u\le t}Y_u$ be the
\emph{running maximum} of $Y$.
The \emph{ascending ladder-height process} is obtained
by parametrizing the running maximum $M$ by the local
time $\ell$ at zero of the \emph{reflected process} $M-Y$.
More precisely, we put
\[
    \mathsf H_s=M_{\ell_s^{-1}},\qquad
    \ell_s^{-1}=\inf\{t\ge0:\ell_t>s\}.
\]
The process $\mathsf H$ is a \emph{subordinator}, that is,
a nondecreasing L\'evy process.
With a suitable normalization of $\ell$,
the Wiener--Hopf factorization gives
\[
    \EE^0 e^{-\lambda\mathsf H_s}
    =e^{-s\kappa(\lambda)};
\]
see \cite{MR1406564,MR3350043}.

The \emph{renewal measure} $\mathcal U$ of $\mathsf H$
is defined by
\[
    \mathcal U(A)=\int_0^\infty
    \PP^0(\mathsf H_s\in A)\,ds,
\]
for Borel sets $A\subseteq[0,\infty)$.
The corresponding renewal function is
\begin{equation}\label{eq:Vdefinition}
    V(x)=\mathcal U([0,x])
    =\int_0^\infty\PP^0(\mathsf H_s\le x)\,ds,
    \qquad x\ge0,
\end{equation}
and we set $V(x)=0$ for $x<0$.
Since
\[
    \int_{[0,\infty)}e^{-\lambda x}\mathcal U(dx)
    =\frac1{\kappa(\lambda)},
\]
we obtain \eqref{eq:Vlaplace}.

The function $V$ is continuous and nondecreasing, with $V(0)=0$
and $V(x)>0$ for $x>0$. We frequently use the subadditivity of $V$
\cite[(2.16)]{MR3350043},
\begin{equation}\label{eq:subadd}
    V(r+s)\le V(r)+V(s),\qquad r,s\ge0.
\end{equation}

Multiplying $\kappa$ by a positive constant divides $V$ by the
same constant, leaving ratios such as $V(x)/V(R)$ unchanged.

The function $V$ is invariant under the semigroup of $Y$ killed
upon leaving $(0,\infty)$ \cite[Lemma~1]{MR2164035}.
In particular, $V$ is harmonic for the killed process.
Consequently, the function
$x\mapsto V(\langle x,e\rangle)$ is harmonic in
the half-space $\{x\in\RR^d:\langle x,e\rangle>0\}$.
This property is used in the construction of
barriers near the boundary of more general open sets.
For further properties of $V$, including those of
its derivative $V'$, see \cite[Section~2.2]{MR3350043}.

If $\psi(r)=\phi(r^2)$ for a complete Bernstein function $\phi$,
then $V$ is itself a Bernstein function and hence concave
\cite[Proposition~4.5]{MR3098066}. In the general unimodal case,
we prove the following weaker property of $V$. We will use it in
Section~\ref{sec:exit} to dispense with the additional regularity
condition (H) of \cite[(3.7)]{MR3350043}.

\begin{proposition}\label{prop:Vlogconc}
The function $V$ is log-concave on $(0,\infty)$.
\end{proposition}

\begin{proof}
The L\'evy density $n$ of the projection $Y$ is even. For $s>0$,
$n(s)=\nu(s)$ if $d=1$, and
\[
    n(s)=\int_{\RR^{d-1}}\nu\!\left(\sqrt{s^2+|w|^2}\right)dw
\]
if $d\ge2$. In either case $n$ is nonincreasing on $(0,\infty)$.
By symmetry, the descending ladder-height process has the same
renewal measure $\cU$ as $\mathsf H$ when the same normalization
is used. By Vigon's formula \cite[proof of Lemma~1]{MR2663630}
and Tonelli's theorem, the L\'evy measure of $\mathsf H$ has density
\begin{equation}\label{eq:ladder-pi}
    \pi_+(r)=\int_{[0,\infty)}
    n(r+s)\,\cU(ds),\qquad r>0,
\end{equation}
which is nonincreasing. See also Pardo, Patie, and Savov
\cite[Lemma~4.11]{PardoPatieSavov2012}.
The result now follows from Lemma~\ref{lem:sub-log}.
\end{proof}

\subsection{Pruitt's concentration function and weak scaling}\label{sec:scales}
Pruitt introduced the \emph{concentration function}
for general L\'evy processes to estimate exit times
and the running maximum of $|X_t|$ \cite[pp.~953--954]{MR632968}.
In our setting, for $r>0$, put
\begin{equation}\label{eq:KHL}
\begin{aligned}
    K(r)&=\frac{a}{r^2}+
    \frac1{r^2}\int_{|z|\le r}|z|^2\nu(dz),\\
    L(r)&=\nu(\{|z|>r\}),\\
    h(r)&=K(r)+L(r).
\end{aligned}
\end{equation}
The function $K$ accounts for the Gaussian part
and jumps of size at most $r$, while $L$ is the tail of the
L\'evy measure, that is, the intensity of jumps
larger than $r$.

Since $\nu$ has a density, the functions $K$, $L$, and $h$
are continuous on $(0,\infty)$.
By Tonelli's theorem,
\begin{equation}\label{eq:h-K}
    h(r)-h(R)=2\int_r^R K(s)\,\frac{ds}{s},
    \qquad 0<r<R.
\end{equation}
In particular, $h$ is continuously differentiable
and $-rh'(r)=2K(r)$ for every $r>0$.

The functions $h$ and $L$ are nonincreasing, whereas $K$ need
not be monotone. However, $r^2K(r)$ is nondecreasing by
\eqref{eq:KHL}, and $r^{-d}K(r)$ is nonincreasing by monotonicity
of $\nu$ and the identity
\[
    \frac{K(r)}{r^d}=\frac{a}{r^{d+2}}+
    \int_{B_1}|z|^2\nu(rz)\,dz.
\]

The function $\psi$ need not be nondecreasing.
We define its \emph{running maximum} (least nondecreasing majorant)
\begin{equation}\label{eq:psi-star-def}
    \psi^*(r)=\sup_{0\le s\le r}\psi(s),
    \qquad r\ge0.
\end{equation}
The function $\psi^*$ is continuous and unbounded.
By \cite[Proposition~2]{MR3165234},
see also \cite[(3.1)]{MR3350043},
\begin{equation}\label{eq:psi-star-pi2}
    \psi(r)\le\psi^*(r)\le\pi^2\psi(r),
    \qquad r\ge0.
\end{equation}
Thus $\psi$ is \emph{almost increasing}, i.e., comparable to a
nondecreasing function. We use \emph{almost decreasing} analogously.
It is perhaps worth noting that monotonicity, in one form or another,
is a recurring theme of this paper.

By \cite[Proposition~2.4]{MR3350043} and
\eqref{eq:psi-star-pi2}, we have the fundamental comparison
\begin{equation}\label{eq:Pruitt}
    \psi(1/r)\asymp_d\psi^*(1/r)
    \asymp_d h(r)\asymp_d V(r)^{-2},
    \qquad r>0.
\end{equation}

Let $f:(0,\infty)\to[0,\infty)$, $\alpha,\beta\in\RR$, $\theta\ge0$,
and $0<c\le1\le C<\infty$. Following \cite[Section~3]{MR3165234}, we define
the \emph{weak lower scaling condition} (WLSC) and the
\emph{weak upper scaling condition} (WUSC) by
\begin{equation}\label{eq:scaling}
\begin{aligned}
    f\in\mathrm{WLSC}(\alpha,\theta,c)
    &\quad\text{if}\quad
    c\lambda^\alpha f(s)\le f(\lambda s),\\
    f\in\mathrm{WUSC}(\beta,\theta,C)
    &\quad\text{if}\quad
    f(\lambda s)\le C\lambda^\beta f(s).
\end{aligned}
\end{equation}
Each inequality is required to hold for all
$\lambda\ge1$ and $s>\theta$.
For $\theta=0$ we speak of \emph{global weak scaling}.
For fixed $\alpha$ and $\theta$, WLSC with some $c>0$ is
equivalent to $r^{-\alpha}f(r)$ being almost increasing on
$(\theta,\infty)$. Similarly, WUSC with some $C\ge1$ is equivalent
to $r^{-\beta}f(r)$ being almost decreasing there
\cite[Lemma~11]{MR3165234}.

By \eqref{eq:psi-star-pi2}, the weak scaling
conditions for $\psi$ and $\psi^*$ are equivalent,
with the same scaling indices and thresholds,
but possibly different constants.

We define the \emph{generalized inverse} of $\psi$ by
\[
    \psi^{-1}(u)=\inf\{r>0:\psi(r)\ge u\},
    \qquad u>0.
\]
Equivalently, $\psi^{-1}$ is the generalized inverse of $\psi^*$.
It is nondecreasing and left-continuous. By continuity,
$\psi(\psi^{-1}(u))=u$.

Weak scaling of $\psi$ can also be expressed in terms of $K$, $L$,
and $h$. See \cite[Proposition~A.4]{MR3729529} and, for \textup{(i)}
in the pure-jump case, \cite[Proposition~4.6]{MR4039012}.
\begin{enumerate}
\item[\textup{(i)}]
WLSC with some positive lower index is equivalent
to $K(r)\asymp h(r)$ for all sufficiently small $r>0$.

\item[\textup{(ii)}]
WUSC with some upper index strictly below $2$
is equivalent to $L(r)\asymp h(r)$ for all
sufficiently small $r>0$.
In this case $a=0$.
\end{enumerate}
The scaling conditions in \textup{(i)} and \textup{(ii)}
hold globally if and only if the respective estimates
hold for all $r>0$.

For comparison, $\psi$ is slowly varying at infinity, i.e.,
regularly varying with index zero, if and only if
\[
    \lim_{r\downarrow0}\frac{K(r)}{h(r)}=0.
\]
Indeed, this condition implies $a=0$, since both $r^2K(r)$
and $r^2h(r)$ tend to $a$, and the sufficiency follows from
\cite[Proposition~4.5]{MR4039012}.
Conversely, if $\psi$ is slowly varying at infinity, then
\cite[Remark~3.2 and Proposition~3.3]{MR3811701}
with index zero and $\lambda=r^{-2}$ give
\[
    e^{-1}K(r)\le \frac{2da}{r^2}
    +\int_{\RR^d}\frac{|z|^2}{r^2}e^{-|z|^2/r^2}\nu(dz)
    =o(\psi(1/r)),\qquad r\downarrow0,
\]
and $\psi(1/r)\asymp_d h(r)$ by \eqref{eq:Pruitt}.

We write $f\asymp g$ if $cg\le f\le Cg$
for positive constants $c,C$ independent of
the variables in the stated ranges.
Without subscripts, the constants may depend on
the process and other fixed parameters.
Subscripts specify all allowed dependencies.

\section{Heat kernels}\label{sec:density}
We begin with bounds that hold for all isotropic unimodal L\'evy
processes.
Table~\ref{tab:density-dictionary} summarizes
the estimates and asymptotic results presented below.
\begin{table}[htbp]
\centering
\caption{Estimates and asymptotics of transition densities.}
\label{tab:density-dictionary}
\small
\renewcommand{\arraystretch}{1.26}
\begin{tabular}{@{}>{\raggedright\arraybackslash}p{.32\linewidth}>{\raggedright\arraybackslash}p{.62\linewidth}@{}}
\toprule
Assumptions on the process & Main conclusions \\
\midrule
All isotropic unimodal L\'evy processes
  & Bounds for annuli and transition densities
    (Theorem~\ref{th:universalheat}). Bounds with the common factor
    $e^{-tL(r)}$ for $r=|x|>0$ if $tK(r)\le 1/(4d)$ (lower bound)
    or $t\sup_{s\ge r}K(s)\le1/(6e)$ (upper bound)
    (Theorem~\ref{th:heat-exp-tail}). \\
Weak Hartman--Wintner condition on $\psi$
  & Characterization of bounded densities at some $t>0$
    (Corollary~\ref{cor:peak-log-growth}). \\
WLSC of $\psi$ with positive lower index
  & Upper bound for the supremum of the density and its converse
    (Theorem~\ref{th:bernoulli-peak}). \\
WLSC and WUSC of $\psi$ with indices $0<\alpha\le\beta<2$
  & Two-sided heat kernel estimates and their converse
    (Theorems~\ref{th:free-heat} and \ref{th:BGR-characterization}). \\
Positive-index regular variation of $\psi$
  & On-diagonal asymptotics for small times and, under the weak
    Hartman--Wintner condition, for large times
    (Proposition~\ref{prop:diag-asymptotic}).
    Off-diagonal asymptotics and converse for $0<\alpha<2$
    (Theorems~\ref{th:CGT} and \ref{th:rv-converse}). \\
$\psi\in\Pi_\ell^\infty$ or $\psi\in\Pi_\ell^0$, $a=0$
  & Sharp asymptotics and converse
    (Theorems~\ref{th:GRT} and \ref{th:dehaan-converse}). \\
$\psi\in\Pi_\ell^\infty$, $\ell$ bounded at infinity
  & Two-sided estimates for small times and distances
    (Theorem~\ref{th:GRT-est}). \\
Weak scaling of $\mathfrak h_\phi$ for subordinate Brownian motions
(see \eqref{eq:critical-F})
  & Two-sided estimates involving jump and Gaussian-type terms
    (Theorem~\ref{th:critical-mimica}). \\
Regular variation of $\mathfrak g_\psi$ with index $2$
(see \eqref{eq:critical-g})
  & Sharp off-diagonal asymptotics
    (Theorem~\ref{th:critical-KM}). \\
\bottomrule
\end{tabular}
\end{table}
\FloatBarrier

\subsection{Universal bounds}
Bogdan, Grzywny, and Ryznar
\cite[Corollaries~6 and~7]{MR3165234}
obtained universal upper bounds for tails and
transition densities in terms of $\psi^*$,
or equivalently $h$.
For pure-jump processes, Grzywny, Ryznar, and Trojan
\cite[Theorem~5.4]{MR4039012} improved the density bound by using
$K$ instead of $h$. Grzywny and Kwa\'snicki \cite[(2.8)]{MR3729529}
stated the bound also for processes with a Gaussian component.

Since $\int_{B_r}|z|^2\,dz=\frac{d}{d+2}r^2|B_r|$,
radial monotonicity of $\nu$ gives
\begin{equation}\label{eq:universal-j}
    \frac13|B_r|\nu(r)
    \le \frac1{r^2}\int_{B_r}|z|^2\nu(dz)
    \le K(r),\qquad r>0.
\end{equation}

In the next two theorems we also allow $\psi$ to be bounded.
In this case $p(t,\cdot)$ denotes the density of the absolutely
continuous part of $p_t$ (see Remark~\ref{rem:atom}).
To specify pointwise values, we take the radial profiles of all
densities appearing in these theorems and their proofs to be
right-continuous on $(0,\infty)$.

\begin{theorem}\label{th:universalheat}
There are constants $c,C>0$, depending only on $d$, such that
for every $t>0$,
\begin{equation}\label{eq:universal-tail}
    \PP^0(r\le |X_t|\le R)\le 1\wedge Ct(h(r)-h(R)),
    \qquad 0<r<R,
\end{equation}
and
\begin{equation}\label{eq:universal-off}
    c\,t\nu(x)\exp\bigl(-Ct h(|x|)\bigr)
    \le p(t,x)\le C\frac{tK(|x|)}{|x|^d},\qquad x\ne0.
\end{equation}
\end{theorem}

\begin{proof}
For pure-jump processes, \eqref{eq:universal-off} follows from
\cite[Proposition~5.3 and Theorem~5.4]{MR4039012}
and the inequality $\psi(1/r)\le 2h(r)$.
The same proofs apply to processes with a Gaussian component.
See also \cite[(2.8)]{MR3729529} for the upper bound.

To cover the compound Poisson case in \eqref{eq:universal-off}, add an
independent isotropic Cauchy process with exponent $\varepsilon|\xi|$.
The constants depend only on $d$. Integrate both bounds against an arbitrary
nonnegative function in $C_c(\RR^d\setminus\{0\})$ and let
$\varepsilon\downarrow0$. The laws converge weakly and the bounding
functions converge locally uniformly away from the origin. This gives
the bounds almost everywhere, hence everywhere off the origin by right
continuity of the radial profiles.

Integrating the upper bound in \eqref{eq:universal-off}
in polar coordinates and using \eqref{eq:h-K},
we obtain \eqref{eq:universal-tail}.
\end{proof}

In the proof of \cite[Theorem~5.4]{MR4039012}, the probability
of $r/2\le |X_t|<r$ is estimated directly. In
\cite[proof of Corollary~7]{MR3165234}, we bounded this probability
by that of $|X_t|\ge r/2$. The direct estimate allows us to replace
$h$ by $K$ in the upper bound for the transition density.
This improvement is particularly significant when $\psi$ is slowly
varying at infinity, since then $K(r)=o(h(r))$ as $r\downarrow0$.

Letting $R\to\infty$ in \eqref{eq:universal-tail}, we obtain the tail bound
\[
    \PP^0(|X_t|\ge r)\le 1\wedge Ct h(r),\qquad t,r>0.
\]
See also \cite[Corollary~6]{MR3165234}.

A lower bound of the form $p(t,x)\ge ct h(|x|)/|x|^d$ for all
sufficiently small $|x|>0$ and $0<th(|x|)<1$ requires weak lower
and upper scaling of $\psi$ with indices strictly between $0$ and $2$
(see Theorem~\ref{th:BGR-characterization}).

We now refine \eqref{eq:universal-off} under suitable smallness
conditions, without assuming weak scaling. Both bounds below contain
the exponential factor $e^{-tL(|x|)}$, the probability that $X$
makes no jump larger than $|x|$ by time $t$.

\begin{theorem}\label{th:heat-exp-tail}
There are positive constants $c_d,C_d$ depending only on $d$
such that for $t>0$, $x\ne0$ and $r=|x|$,
\begin{align}
    p(t,x)&\ge c_d t\nu(r)e^{-tL(r)}
    &&\text{if } tK(r)\le\frac1{4d},\label{eq:heat-exp-lower}\\
    p(t,x)&\le C_d\frac{tK(r)}{r^d}e^{-tL(r)}
    &&\text{if } t\sup_{s\ge r}K(s)\le\frac1{6e}.\label{eq:heat-exp-upper}
\end{align}
\end{theorem}

\begin{proof}
Fix $t>0$ and $x\ne0$, and put $r=|x|$. Let
$f(z)=\nu(z)\wedge\nu(r)$ and $g(z)=\nu(z)-f(z)$ for $z\ne0$,
and set $f(0)=\nu(r)$. Both functions are radially nonincreasing
and $g$ vanishes outside $B_r$. Define
\[
    \lambda=\int_{\RR^d}f(z)\,dz=L(r)+|B_r|\nu(r).
\]
Write $X=Y+Z$, where $Y$ and $Z$ are independent, $Y$ has
the same Gaussian part as $X$ and L\'evy density $g$, and $Z$
is a compound Poisson process with L\'evy density $f$. We have
\[
    \PP^0(Z_t\in dz)=e^{-t\lambda}\left(
    \delta_0(dz)+\sum_{n=1}^\infty\frac{t^n}{n!}f^{*n}(z)\,dz\right).
\]
Let $\mu_t$ be the law of $Y_t$ under $\PP^0$ and let $q(t,\cdot)$
be the density of its absolutely continuous part. By independence,
\begin{equation}\label{eq:heat-poisson-split}
    p(t,y)=e^{-t\lambda}\left(q(t,y)+
    \sum_{n=1}^\infty\frac{t^n}{n!}(\mu_t*f^{*n})(y)\right).
\end{equation}
Indeed, \eqref{eq:heat-poisson-split} certainly holds almost everywhere.
Furthermore, the series converges uniformly in $y$, since
\[
    \|\mu_t*f^{*n}\|_\infty\le\|f^{*n}\|_\infty
    \le\nu(r)\lambda^{n-1}.
\]
We have
\[
    \mu_t*f^{*n}=\mu_t(\{0\})f^{*n}+q(t,\cdot)*f^{*n}.
\]
Since $f\in L^1\cap L^\infty$ and $q(t,\cdot)\in L^1$, the functions
$f^{*n}$ are continuous for $n\ge2$ and $q(t,\cdot)*f^{*n}$ are
continuous for $n\ge1$. Thus the series in \eqref{eq:heat-poisson-split}
differs from $t\mu_t(\{0\})f$ by a continuous function.
By right-continuity of the radial profiles, \eqref{eq:heat-poisson-split}
holds for every $y\ne0$.

Taking $y=x$ and keeping only the term $n=1$, we obtain
\[
\begin{aligned}
    p(t,x)&\ge te^{-t\lambda}(\mu_t*f)(x)\\
    &\ge te^{-t\lambda}\nu(r)\PP^0(|x-Y_t|\le r).
\end{aligned}
\]
Put $\theta=x/r$,
\[
    \Gamma_\theta=\{y\in\RR^d:\langle y,\theta\rangle\ge |y|/2\}
    \quad\text{and}\quad
    \gamma_d=\frac{|\Gamma_\theta\cap B_1|}{|B_1|}.
\]
If $y\in\Gamma_\theta$ and $|y|\le r$, then
\[
    |x-y|^2\le r^2-r|y|+|y|^2\le r^2.
\]
By isotropy, since $0\in\Gamma_\theta$,
\[
\begin{aligned}
    \PP^0(|x-Y_t|\le r)
    &\ge \PP^0(Y_t\in\Gamma_\theta,\,|Y_t|\le r)\\
    &\ge \gamma_d\PP^0(|Y_t|\le r).
\end{aligned}
\]
Moreover, we have
\[
    \EE^0|Y_t|^2=t\left(2da+\int_{B_r}|z|^2g(z)\,dz\right)
    \le 2dtr^2K(r).
\]
By Markov's inequality,
\[
    \PP^0(|Y_t|\le r)\ge1-2dtK(r)\ge1/2
\]
if $tK(r)\le1/(4d)$. Also, by \eqref{eq:universal-j},
$|B_r|\nu(r)\le3K(r)$. Hence
\[
    p(t,x)\ge\frac{\gamma_d}{2}t\nu(r)e^{-t\lambda}
    \ge\frac{\gamma_d}{2}e^{-3/(4d)}t\nu(r)e^{-tL(r)}.
\]
This proves \eqref{eq:heat-exp-lower}.

For the upper bound put
\[
    M=\sup_{s\ge r}K(s)\le h(r).
\]
Since $g\le\nu$, Theorem~\ref{th:universalheat} applied to $Y$ gives
\[
    q(t,x)\le C(d)tK(r)r^{-d}.
\]
For $z\ne0$, put $s=r\vee|z|$. Then $f(z)=\nu(s)$, so by \eqref{eq:universal-j},
\[
    \big|B_{|z|}\big|\,f(z)\le |B_s|\nu(s)\le 3K(s)\le3M.
\]
If $M=0$, then $f=0$ by \eqref{eq:universal-j}. Otherwise, for $u>0$,
the set $\{z:f(z)>u\}$ lies in the ball $|B_1||z|^d<3M/u$. In either case,
\[
    |\{z:f(z)>u\}|\le\frac{3M}{u},\qquad u>0.
\]
For $p>1$, integration over the level sets gives
\[
\begin{aligned}
    \|f\|_p^p
    &=p\int_0^{\nu(r)}u^{p-1}|\{z:f(z)>u\}|\,du\\
    &\le 3M\frac{p}{p-1}\nu(r)^{p-1}.
\end{aligned}
\]
For $n\ge2$ we take $p=n/(n-1)$ and apply Young's convolution
inequality to obtain
\[
    \|f^{*n}\|_\infty\le\|f\|_p^n
    \le(3Mn)^{n-1}\nu(r).
\]
Since $\mu_t$ is a probability measure and $n!\ge(n/e)^n$,
\[
\begin{aligned}
    \sum_{n=1}^\infty\frac{t^n}{n!}(\mu_t*f^{*n})(x)
    &\le t\nu(r)\sum_{n=1}^\infty
        \frac{n^{n-1}}{n!}(3Mt)^{n-1}\\
    &\le et\nu(r)\sum_{n=1}^\infty(3eMt)^{n-1}\\
    &\le 2e\,t\nu(r)
\end{aligned}
\]
provided $tM\le1/(6e)$.
Now \eqref{eq:heat-exp-upper} follows from \eqref{eq:heat-poisson-split},
\eqref{eq:universal-j} and $\lambda\ge L(r)$.
\end{proof}

Cho, Kang, and Kim \cite[Proposition~2.12 and Corollary~2.13]{MR4311112}
obtained related estimates for pure-jump processes under weak scaling
assumptions on the L\'evy density. For further whole-space heat kernel
estimates under more specific assumptions on the intensity of small
jumps, see \cite[Section~2, in particular Corollary~2.10]{MR4311112}.

The reader may check that \eqref{eq:heat-exp-upper} strengthens
the estimate in \cite[Remark~5]{MR4039012}.
Moreover, \eqref{eq:heat-exp-upper} holds in dimension one.

\begin{example}\label{ex:truncated-log}
Consider the pure-jump process with L\'evy density
\[
    \nu(z)=\frac{1}{d|B_1|}|z|^{-d}\1_{\{|z|<1\}}.
\]
By polar integration,
\[
    K(r)=\frac{(r\wedge1)^2}{2r^2},
    \qquad L(r)=\left(\log\frac1r\right)_+.
\]
In particular, for $0<r<1$,
\[
    K(r)=\sup_{s\ge r}K(s)=\frac12,
    \qquad e^{-tL(r)}=r^t.
\]
Thus, by Theorem~\ref{th:heat-exp-tail},
\[
    p(t,x)\asymp_d t|x|^{t-d},
    \qquad 0<|x|<1,\quad
    0<t\le\frac1{2d}\wedge\frac1{3e}.
\]
This is much better than \eqref{eq:universal-off} when
$t\log(1/|x|)$ is large.\hfill$\square$
\end{example}

The preceding bounds concern the density away
from the origin. Before turning to estimates
under weak scaling, we briefly discuss the
finiteness of $p(t,0)$.

For a compound Poisson process with intensity
$\lambda=\nu(\RR^d)>0$, the absolutely continuous part of $p_t$
has density
\[
    p(t,x)=e^{-t\lambda}\sum_{n=1}^{\infty}
    \frac{t^n}{n!}\nu^{*n}(x),\qquad |x|>0.
\]
The first term gives
\[
    p(t,0)\ge te^{-t\lambda}\nu(0+).
\]
If $\nu(0+)<\infty$, then
$\|\nu^{*n}\|_\infty\le\lambda^{n-1}\nu(0+)$
by Young's inequality, whence
\[
    p(t,0)\le\frac{1-e^{-t\lambda}}{\lambda}\nu(0+).
\]
Thus $p(t,0)<\infty$ if and only if $\nu(0+)<\infty$, and then
\[
    p(t,0)\sim t\nu(0+),\qquad t\downarrow0.
\]

We now return to our assumption that $\psi$ is unbounded.
Here is a consequence of Fourier inversion.

\begin{proposition}\label{prop:peak-fourier}
For every $t>0$,
\begin{equation}\label{eq:fourier-peak}
    \sup_{x\in\RR^d}p(t,x)=p(t,0)
    =(2\pi)^{-d}\int_{\RR^d}e^{-t\psi(\xi)}\,d\xi,
\end{equation}
with $+\infty$ allowed.
\end{proposition}

\begin{proof}
Let $g_\varepsilon$ be the Gaussian density
with Fourier transform $e^{-\varepsilon|\xi|^2}$.
By Fourier inversion,
\[
    (p(t,\cdot)*g_\varepsilon)(0)
    =(2\pi)^{-d}\int_{\RR^d}
    e^{-t\psi(\xi)-\varepsilon|\xi|^2}\,d\xi.
\]
By unimodality and a change of variables, the left-hand
side increases to $p(t,0)$ as $\varepsilon\downarrow0$.
Monotone convergence gives the result.
\end{proof}

We call condition \textup{(iii)} below the \emph{weak
Hartman--Wintner condition}; see \cite[p.~126, $(\mathrm{HW}_{1/t})$]{MR3010850}.

\begin{corollary}\label{cor:peak-log-growth}
The following conditions are equivalent:
\begin{enumerate}
\item[\textup{(i)}]
$p(t,0)<\infty$ for some $t>0$;
\item[\textup{(ii)}]
$e^{-t\psi}\in L^1(\RR^d)$ for some $t>0$;
\item[\textup{(iii)}]
$\displaystyle\liminf_{r\to\infty}
\frac{\psi(r)}{\log r}>0$.
\end{enumerate}
\end{corollary}

\begin{proof}
The equivalence of \textup{(i)} and \textup{(ii)}
follows from \eqref{eq:fourier-peak}.
If \textup{(ii)} holds, then
\[
    c_dr^d e^{-t\psi^*(r)}
    \le \int_{\RR^d}e^{-t\psi(\xi)}\,d\xi<\infty.
\]
Hence
\[
    \liminf_{r\to\infty}\frac{\psi^*(r)}{\log r}
    \ge\frac{d}{t}.
\]
By \eqref{eq:psi-star-pi2}, \textup{(iii)} follows.

Conversely, \textup{(iii)} implies that
$\psi(r)\ge c\log r$ for some $c>0$ and all
sufficiently large $r$.
Thus \textup{(ii)} holds for $t>d/c$.
\end{proof}

\begin{example}[Geometric stable and iterated logarithmic exponents]
\label{ex:geometric-stable}
For the \emph{geometric stable process} with characteristic exponent
$\psi(r)=\log(1+r^\alpha)$, $0<\alpha\le2$, we have
$e^{-t\psi(r)}=(1+r^\alpha)^{-t}$. By \eqref{eq:fourier-peak},
\[
 p(t,0)<\infty\quad\text{if and only if}\quad \alpha t>d.
\]
Let $\psi_1(r)=\log(1+r^2)$ and
$\psi_2(r)=\log(1+\psi_1(r))$. Both are exponents of subordinate
Brownian motions, by closure of Bernstein functions under composition
\cite[Corollary~3.8(iii)]{MR2978140}.
Since $\psi_2(r)\sim\log\log r$ at infinity,
Corollary~\ref{cor:peak-log-growth} gives $p(t,0)=\infty$ for every
$t>0$ for $\psi_2$.

For $\psi=\psi_1+b\psi_2$, $b>0$, we have, for fixed $t>0$,
\[
    e^{-t\psi(r)}\sim 2^{-bt}r^{-2t}(\log r)^{-bt},
    \qquad r\to\infty.
\]
By \eqref{eq:fourier-peak} in polar coordinates, $p(t,0)<\infty$
for $t>d/2$ and $p(t,0)=\infty$ for $t<d/2$.
At the critical time,
\[
    p(d/2,0)<\infty\quad\text{if and only if}\quad b>2/d.
    \tag*{$\square$}
\]
\end{example}
\subsection{Estimates under weak scaling}
\label{sec:peak-equivalence}\label{sec:off-diagonal}

By \eqref{eq:h-K} and \eqref{eq:Pruitt}, $h$ is continuous
and strictly decreasing from $\infty$ to $0$.
Its inverse $h^{-1}$ is also continuous and strictly decreasing.

We will characterize the upper bound for $p(t,0)$ in terms of
$h^{-1}(1/t)$ using weak lower scaling of $\psi$.
The following theorem is a special case of a result
of Grzywny and Szczypkowski for general L\'evy
processes.

\begin{theorem}[\cite{MR4140542}]
\label{th:bernoulli-peak}
The following conditions are equivalent.
\begin{enumerate}
\item[\textup{(i)}]
There exist $T>0$ and $C>0$ such that
\begin{equation}\label{eq:peak}
    p(t,0)\le C[h^{-1}(1/t)]^{-d},
    \qquad 0<t<T.
\end{equation}

\item[\textup{(ii)}]
There are $\alpha\in(0,2]$, $\theta\ge0$ and
$c\in(0,1]$ such that
\[
    \psi\in\mathrm{WLSC}(\alpha,\theta,c).
\]
\end{enumerate}
Moreover, we can take $T=\infty$ in \eqref{eq:peak}
if and only if \textup{(ii)} holds with $\theta=0$.
\end{theorem}

\begin{proof}
The result follows from \cite[Theorem~3.1]{MR4140542}
by \eqref{eq:psi-star-pi2} and \eqref{eq:fourier-peak}.
\end{proof}

\begin{corollary}[\cite{MR4140542}]
\label{cor:bernoulli-peak}
Suppose that $\psi\in\mathrm{WLSC}(\alpha,\theta,c)$
for some $\alpha>0$.
There is a constant $c_d>0$ such that for every
$T>0$ there is $C>0$ satisfying
\begin{equation}\label{eq:peak-two-sided}
    c_d[h^{-1}(1/t)]^{-d}
    \le p(t,0)
    \le C[h^{-1}(1/t)]^{-d},
    \qquad 0<t<T.
\end{equation}
The constant $C$ may depend on $d,\alpha,\theta,c,T$
and $h$.

If $\theta=0$, we can take $T=\infty$ and $C=C(d,\alpha,c)$.
\end{corollary}

\begin{proof}
The upper bound follows from
\cite[Corollary~3.9]{MR4140542}.

For the lower bound, put $r=h^{-1}(1/t)$.
By \eqref{eq:Pruitt}, $t\psi(\xi)\le C_d$
for $|\xi|\le 1/r$.
Integrating over this ball in \eqref{eq:fourier-peak}
gives the lower bound.
\end{proof}

The lower bound in \eqref{eq:peak-two-sided} holds for all $t>0$
without any scaling assumption. By Corollary~\ref{cor:peak-log-growth}
and \cite[Theorem~3.12]{MR4140542}, the upper bound holds for all
sufficiently large $t$ if and only if $\psi$ satisfies both the
weak Hartman--Wintner condition and weak lower scaling at zero
with a positive index.

Combining \eqref{eq:peak} and \eqref{eq:universal-off},
we obtain
\begin{equation}\label{eq:universal-off-h}
    p(t,x)\le C\left(
        [h^{-1}(1/t)]^{-d}
        \wedge\frac{tK(|x|)}{|x|^d}
    \right),
    \qquad 0<t<T,\quad x\ne0.
\end{equation}

The integral of the right-hand side over $\RR^d$
is bounded uniformly in $t$.
Indeed, putting $r=h^{-1}(1/t)$ and using
\eqref{eq:h-K}, we have
\[
    \int_{\RR^d}
    \left(r^{-d}\wedge\frac{tK(|x|)}{|x|^d}\right)dx
    \le C_d(1+th(r))=2C_d.
\]

We now add weak upper scaling of $\psi$.
We recall the following global estimates from
\cite[Theorem~21 and Corollary~23]{MR3165234}.

\begin{theorem}\label{th:free-heat}
Suppose that for some $0<\alpha\le\beta<2$ and $0<c\le1\le C$,
\[
    \psi\in\mathrm{WLSC}(\alpha,0,c)
    \cap\mathrm{WUSC}(\beta,0,C).
\]
Then, for every $t>0$ and $x\ne0$,
\begin{equation}\label{eq:freeheat}
    p(t,x)\asymp_{d,\alpha,\beta,c,C}
    \left([h^{-1}(1/t)]^{-d}
    \wedge\frac{th(|x|)}{|x|^d}\right).
\end{equation}
Moreover,
\begin{equation}\label{eq:levy-comparison}
    \nu(r)\asymp_{d,\alpha,\beta,c,C}
    \frac{h(r)}{r^d},\qquad r>0.
\end{equation}
\end{theorem}

The minimum in \eqref{eq:freeheat} equals its
first term for $0<|x|\le h^{-1}(1/t)$ and its second
term for $|x|\ge h^{-1}(1/t)$.
We call these the \emph{near-diagonal} and
\emph{off-diagonal} ranges, respectively.

In \eqref{eq:freeheat}, the first term may be replaced
by $[\psi^{-1}(1/t)]^d$, and the second by $t\nu(|x|)$,
$tK(|x|)/|x|^d$, or $t\psi(1/|x|)/|x|^d$.
In the off-diagonal range we thus have
\[
    \frac{p(t,x)}{t}\asymp \nu(|x|)
    \asymp \frac{K(|x|)}{|x|^d}
    \asymp \frac{h(|x|)}{|x|^d},
    \qquad |x|\ge h^{-1}(1/t).
\]
In \cite[p.~3545]{MR3165234}, we called estimates of this form,
including their one-sided versions, \emph{common bounds}.

\begin{renewalremark}[Weak scaling at infinity]
Suppose that the scaling conditions of Theorem~\ref{th:free-heat}
hold with $\theta>0$. Then there exist $T_0,R_0>0$ such that
\[
    p(t,x)\asymp [h^{-1}(1/t)]^{-d}
    \wedge\frac{th(|x|)}{|x|^d},
    \qquad 0<t<T_0,\quad 0<|x|<R_0.
\]
See \cite[Theorem~21]{MR3165234}.
By \eqref{eq:universal-off-h}, the upper bound holds for every
$T>0$, all $0<t<T$ and $x\ne0$, with a constant that may also
depend on $\theta,T$, and $h$.
\end{renewalremark}

The less obvious fact, established in
\cite[Theorem~26]{MR3165234}, is that weak scaling
is not only sufficient for these estimates
but also necessary.
In fact, the lower bound for either the transition
density or the L\'evy density implies both weak
scaling conditions.

\begin{theorem}[\cite{MR3165234}, Theorem~26]
\label{th:BGR-characterization}
The following conditions are equivalent.
\begin{enumerate}
\item[\textup{(i)}]
For some $0<\alpha\le\beta<2$, $\theta\ge0$,
$c\in(0,1]$ and $C\ge1$,
\[
    \psi\in\mathrm{WLSC}(\alpha,\theta,c)
    \cap\mathrm{WUSC}(\beta,\theta,C).
\]

\item[\textup{(ii)}]
There exist $r_0,c_0>0$ such that
\begin{equation}\label{eq:lower-heat-characterization}
    p(t,x)\ge c_0\frac{th(|x|)}{|x|^d}
\end{equation}
whenever $0<|x|<r_0$ and $0<th(|x|)<1$.

\item[\textup{(iii)}]
There exist $r_1,c_1>0$ such that
\begin{equation}\label{eq:lower-levy-characterization}
    \nu(r)\ge c_1\frac{h(r)}{r^d},
    \qquad 0<r<r_1.
\end{equation}
\end{enumerate}
The equivalence also holds with $\theta=0$ in
\textup{(i)} and with the restrictions $|x|<r_0$
and $r<r_1$ omitted in \textup{(ii)} and
\textup{(iii)}, respectively.
\end{theorem}

\begin{proof}
The implication \textup{(i)}$\Rightarrow$\textup{(ii)} follows
from the preceding remark, since $th(|x|)<1$ places $x$ in the
off-diagonal range and forces $t\to0$ as $|x|\to0$.

Dividing \eqref{eq:lower-heat-characterization} by $t$ and
letting $t\downarrow0$, we obtain
\eqref{eq:lower-levy-characterization} almost everywhere by
vague convergence, and hence everywhere by monotonicity of $\nu$
and continuity of $h$.

Finally, by radial monotonicity, \eqref{eq:lower-levy-characterization},
and $h(2r)\ge h(r)/4$,
\[
    K(r)\wedge L(r)\ge c_d r^d\nu(2r)
    \ge c h(r),\qquad 0<2r<r_1.
\]
Thus \textup{(iii)} implies \textup{(i)} by
Section~\ref{sec:scales}.

The global case follows in the same way, using
Theorem~\ref{th:free-heat}.
\end{proof}

The off-diagonal lower bound \eqref{eq:lower-heat-characterization}
alone rules out a Gaussian component, which is allowed in the
on-diagonal estimate \eqref{eq:peak-two-sided}.

\begin{example}[Truncated stable processes]\label{ex:truncated-stable}
Let $a=0$ and
\[
    \nu(r)=c_0r^{-d-\alpha}\1_{(0,1)}(r),
\]
where $c_0>0$ and $0<\alpha<2$. By \eqref{eq:LK},
$\psi(u)\asymp u^\alpha$ for $u\ge1$.
Thus \eqref{eq:freeheat} holds for sufficiently small $t$ and $|x|$.

For $r\ge1$, however, $\nu(r)=0$ and $K(r)=h(r)\asymp r^{-2}$.
For fixed $|x|>1$, radial monotonicity and vague convergence give
\[
    \frac{p(t,x)}{t}
    \le \frac{\PP^0(1<|X_t|<|x|)}
    {t|B_{|x|}\setminus B_1|}
    \longrightarrow 0,\qquad t\downarrow0.
\]
Thus the lower bound in \eqref{eq:freeheat} fails for every
fixed $|x|>1$ as $t\downarrow0$.

In fact, by \cite[Theorem~1.4, (1.20)]{MR2806700},
there exist $c,C>0$ such that
\[
    c\exp\left(-C|x|\log\frac{|x|}{t}\right)
    \le p(t,x)\le
    C\exp\left(-c|x|\log\frac{|x|}{t}\right)
\]
for $0<t\le1$ and $|x|\ge1$.\hfill$\square$
\end{example}

For the L\'evy density and the potential kernel of the standard
isotropic stable process we use the notation
\begin{equation}\label{eq:Adalpha}
    \mathcal A(d,\gamma)
    =\frac{\Gamma((d-\gamma)/2)}
           {2^\gamma\pi^{d/2}|\Gamma(\gamma/2)|},
    \qquad -2<\gamma<d,\quad\gamma\ne0.
\end{equation}
For $0<\alpha<2$, the normalizing constant in the L\'evy density is
\[
    \LevyConst{\alpha}
    =\frac{\alpha 2^{\alpha-1}\Gamma((d+\alpha)/2)}
           {\pi^{d/2}\Gamma(1-\alpha/2)}.
\]
\begin{example}\label{ex:power-log}
Following \cite[Example~4.14]{MR4635724}, consider
the pure-jump process with L\'evy density
\[
    \nu(r)=\LevyConst{\alpha}
    r^{-d-\alpha}\log^\beta(e+r),
\]
where $0<\alpha<2$ and $\beta<0$.

We have
\[
    \psi(r)\asymp r^\alpha
    \log^\beta(e+1/r),\qquad r>0.
\]
Thus $\psi$ satisfies global weak lower scaling
with index $\alpha$ and global weak upper scaling
with any index in $(\alpha,2)$. The two-sided
estimates of Theorem~\ref{th:free-heat} therefore
apply, although the process is not stable.\hfill$\square$
\end{example}

\subsection{Asymptotics under regular variation}
\label{sec:regular-variation}

Weak scaling gives estimates up to multiplicative
constants. Under regular variation, we can identify
the leading terms of the transition density.

We write $\psi\in\mathrm{RV}_\alpha^\infty$ and
$\psi\in\mathrm{RV}_\alpha^0$ for regular variation
with index $\alpha$ at infinity and at zero,
respectively.

We begin with the asymptotics of $p(t,0)$,
including the case $\alpha=2$.

\begin{proposition}[{\cite[Remark~2]{MR3646773}}]\label{prop:diag-asymptotic}
Let $\alpha\in(0,2]$.
If $\psi\in\mathrm{RV}_\alpha^\infty$, then
\begin{equation}\label{eq:diag-asymptotic-infty}
    p(t,0)\sim\DiagConst{\alpha}[\psi^{-1}(1/t)]^d,
    \qquad t\downarrow0.
\end{equation}
If $\psi\in\mathrm{RV}_\alpha^0$ and
$p(t_0,0)<\infty$ for some $t_0>0$, then
\begin{equation}\label{eq:diag-asymptotic-zero}
    p(t,0)\sim\DiagConst{\alpha}[\psi^{-1}(1/t)]^d,
    \qquad t\to\infty,
\end{equation}
where
\[
    \DiagConst{\alpha}
    =\frac{2^{1-d}\Gamma(1+d/\alpha)}
           {d\pi^{d/2}\Gamma(d/2)}.
\]
\end{proposition}

\begin{proof}
Put $b_t=\psi^{-1}(1/t)$ and substitute $\xi=b_t z$ in
\eqref{eq:fourier-peak}. In either limit, regular variation gives
$t\psi(b_t|z|)\to |z|^\alpha$. For \eqref{eq:diag-asymptotic-infty},
Potter's bounds give $t\psi(b_t|z|)\ge c|z|^{\alpha/2}$
for $|z|\ge1$ and all sufficiently small $t$.
For \eqref{eq:diag-asymptotic-zero}, the same bound holds for
$1\le |z|\le\eta/b_t$ and all sufficiently large $t$, with $\eta>0$
small and fixed. By \eqref{eq:psi-star-pi2}, the contribution of
$|z|>\eta/b_t$ to the rescaled integral is bounded by
\[
  b_t^{-d}e^{-(t-t_0)\psi(\eta)/\pi^2}
  \int_{\RR^d} e^{-t_0\psi(|\xi|)}\,d\xi=o(1),
\]
since $b_t\ge c t^{-2/\alpha}$ for large $t$ by Potter's bounds.
Thus dominated convergence gives
\[
  b_t^{-d}p(t,0)\longrightarrow
  (2\pi)^{-d}\int_{\RR^d}e^{-|z|^\alpha}\,dz=\DiagConst{\alpha}.
  \qedhere
\]
\end{proof}

\noindent\textit{Example}~\ref{ex:power-log} (continued).
In this example,
\[
    \psi(r)\sim r^\alpha,\qquad r\to\infty,
\]
and
\[
    \psi(r)\sim r^\alpha\log^\beta(1/r),
    \qquad r\downarrow0.
\]
Proposition~\ref{prop:diag-asymptotic} gives
\[
    p(t,0)\sim\DiagConst{\alpha}t^{-d/\alpha},
    \qquad t\downarrow0,
\]
whereas for large times
\[
    p(t,0)\sim
    \DiagConst{\alpha}t^{-d/\alpha}
    \left(\frac{\log t}{\alpha}\right)^{-d\beta/\alpha},
    \qquad t\to\infty.
\]
Thus the logarithmic factor in the L\'evy density
affects the large-time asymptotics but not the
small-time asymptotics of $p(t,0)$.\hfill$\square$

\begin{example}[Gaussian and stable asymptotics]
\label{ex:gaussian-stable}\label{ex:relativistic}
Let $0<\alpha<2$. For the sum of Brownian motion and an independent
standard isotropic $\alpha$-stable process, we have
\[
    \psi(r)=r^2+r^\alpha.
\]
By Proposition~\ref{prop:diag-asymptotic},
\[
    p(t,0)\sim
    \begin{cases}
        (4\pi t)^{-d/2}, & t\downarrow0,\\[4pt]
        \DiagConst{\alpha}t^{-d/\alpha}, & t\to\infty.
    \end{cases}
\]
For the relativistic $\alpha$-stable process with mass $m>0$, we have
\[
    \psi_m(r)=(r^2+m^{2/\alpha})^{\alpha/2}-m.
\]
By Proposition~\ref{prop:diag-asymptotic},
\[
    p(t,0)\sim
    \begin{cases}
        \DiagConst{\alpha}t^{-d/\alpha}, & t\downarrow0,\\[6pt]
        \left(2\pi\alpha m^{1-2/\alpha}t\right)^{-d/2}, & t\to\infty.
    \end{cases}
    \tag*{$\square$}
\]
\end{example}

We now turn to off-diagonal asymptotics under
regular variation of $\psi$, which were obtained
by Cygan, Grzywny, and Trojan
\cite[Theorems~4 and 5]{MR3646773}.

\begin{theorem}\label{th:CGT}
Let $\alpha\in(0,2)$.
If $\psi\in\mathrm{RV}_\alpha^\infty$, then
\begin{equation}\label{eq:CGT-small}
    \frac{p(t,x)}{t|x|^{-d}\psi(1/|x|)}
    \to\LevyConst{\alpha}
    \quad\text{as } |x|\to0,\quad t\psi(1/|x|)\to0.
\end{equation}

If $\psi\in\mathrm{RV}_\alpha^0$, then
\eqref{eq:CGT-small} holds as $|x|\to\infty$
and $t\psi(1/|x|)\to0$.
\end{theorem}

In both limits, $t$ is small relative to
$1/\psi(1/|x|)$.
Note that when $|x|\to\infty$, the time $t$
need not tend to zero.

The proof in \cite{MR3646773} first establishes
the asymptotics of $\PP(|X_t|\ge r)$ by a
Tauberian argument. Unimodality then allows one
to bound the transition density from above and
below by its averages over suitable annuli.

\noindent\textit{Example}~\ref{ex:power-log} (continued).
By Theorem~\ref{th:CGT},
\[
    p(t,x)\sim
    \LevyConst{\alpha}t|x|^{-d-\alpha}
\]
as $|x|\to0$ and $t|x|^{-\alpha}\to0$, while
\[
    p(t,x)\sim
    \LevyConst{\alpha}t|x|^{-d-\alpha}
    \log^\beta |x|
\]
as $|x|\to\infty$ and
$t|x|^{-\alpha}\log^\beta|x|\to0$.
In both cases, $p(t,x)\sim t\nu(|x|)$.\hfill$\square$

The following result is the analogue of Theorem~\ref{th:BGR-characterization}
for regular variation.
\begin{theorem}[\cite{MR3646773}, Theorems~6 and 7]
\label{th:rv-converse}
The following assertions are equivalent:
\begin{enumerate}
\item[\textup{(i)}]
    $\psi\in\mathrm{RV}_\alpha^\infty$
    for some $\alpha\in(0,2)$.

\item[\textup{(ii)}]
    For some $c\in(0,\infty)$,
    \[
        \frac{p(t,x)}{t|x|^{-d}\psi(1/|x|)}\to c
        \quad\text{as } |x|\to0,\quad t\psi(1/|x|)\to0.
    \]

\item[\textup{(iii)}]
    For some $c'\in(0,\infty)$,
    \[
        \frac{r^d \nu(r)}{\psi(1/r)}
        \to c',
        \qquad r\downarrow0.
    \]
\end{enumerate}
Whenever these assertions hold,
$c=c'=\LevyConst{\alpha}$, see \eqref{eq:Adalpha}.

The same equivalence holds for regular variation
of $\psi$ at zero, with $|x|\to\infty$ in
\textup{(ii)} and $r\to\infty$ in \textup{(iii)}.
\end{theorem}

The implication \textup{(i)}$\Rightarrow$\textup{(ii)}
is Theorem~\ref{th:CGT}.
For \textup{(ii)}$\Rightarrow$\textup{(iii)}, we argue as in the
proof of Theorem~\ref{th:BGR-characterization}. By vague convergence
as $t\downarrow0$, the bounds $c\pm\varepsilon$ for the quotient
in \textup{(ii)} pass to the quotient in \textup{(iii)}, first
almost everywhere and then everywhere by monotonicity of $\nu$
and continuity of $\psi$. Thus $c'=c$.
To prove \textup{(iii)}$\Rightarrow$\textup{(i)},
the authors first establish weak scaling of $\psi$
and then apply the Drasin--Shea Tauberian theorem
to the L\'evy--Khintchine formula.

Note that the existence of a positive finite
limit in \textup{(ii)} or \textup{(iii)} suffices
to establish regular variation of $\psi$.

\begin{example}[Stable and semistable processes]\label{ex:stable-semistable}
Let $0<\alpha<2$. The standard isotropic $\alpha$-stable process
has characteristic exponent $\psi(r)=r^\alpha$ and L\'evy density
$\LevyConst{\alpha}r^{-d-\alpha}$.
For comparison, let $X$ be a pure-jump isotropic L\'evy process with
\[
 \nu(r)=r^{-d-\alpha}(1+\varepsilon\sin(\log r)),
\]
where $0<\varepsilon<1/2$.
Since $(d+\alpha)(1-\varepsilon)>\varepsilon$, we have $\nu'(r)<0$.
Comparison with the stable L\'evy density gives $\psi(r)\asymp r^\alpha$.
For both processes, Theorem~\ref{th:free-heat} gives
\[
 p(t,x)\asymp t^{-d/\alpha}\wedge t|x|^{-d-\alpha},
 \qquad t>0,\quad x\ne0.
\]
On the other hand, for the second process, putting $q=e^{2\pi}$ and
changing variables in \eqref{eq:LK} gives $\psi(qr)=q^\alpha\psi(r)$.
Thus $X$ is strictly semistable, see \cite[Definition~13.2]{MR1739520}.
If $\psi$ were regularly varying at infinity, its index would be
$\alpha$ and for every $s>0$,
\[
 \frac{\psi(s)}{\psi(1)}
 =\lim_{n\to\infty}\frac{\psi(q^ns)}{\psi(q^n)}=s^\alpha.
\]
By uniqueness of the L\'evy measure this contradicts the choice of $\nu$.
The density estimates keep the quotient in \eqref{eq:CGT-small}
bounded and bounded away from zero in the specified limit, while
Theorem~\ref{th:rv-converse} rules out its convergence.
The same argument with $q^{-n}$ applies at zero.\hfill$\square$
\end{example}

\subsection{Asymptotics under de Haan conditions}
\label{sec:slowly-varying}

The constant $\LevyConst{\alpha}$ in
\eqref{eq:CGT-small} tends to zero as
$\alpha\downarrow0$. For slowly varying $\psi$,
a different normalization is needed.

Slow variation of $\psi$ at infinity means that
$\psi(\lambda r)/\psi(r)\to1$ as $r\to\infty$
for every $\lambda>0$.
To describe the difference
$\psi(\lambda r)-\psi(r)$, we introduce
the de Haan condition.

Let $\ell$ be a positive function slowly varying
at infinity. We say that $\psi$ belongs to the
\emph{de Haan class} $\Pi^\infty_\ell$ if
\begin{equation}\label{eq:deHaan}
    \frac{\psi(\lambda r)-\psi(r)}{\ell(r)}
    \to\log\lambda,\qquad r\to\infty,
\end{equation}
for every $\lambda>0$.
We call $\ell$ the \emph{auxiliary function}.

The class $\Pi^0_\ell$ is defined similarly,
with $\ell$ slowly varying at zero and
$r\downarrow0$ in \eqref{eq:deHaan}.

\noindent\textit{Example}~\ref{ex:geometric-stable} (continued).
For every $0<\alpha\le2$, the function $\psi(r)=\log(1+r^\alpha)$
belongs to $\Pi^\infty_\ell$ with $\ell(r)=\alpha$.
For the iterated logarithm $\psi_2$, direct calculation gives
$\psi_2\in\Pi^\infty_\ell$ with $\ell(r)=1/\log r$ near infinity.\hfill$\square$

Grzywny, Ryznar, and Trojan \cite{MR4039012}
obtained the following asymptotics for
characteristic exponents in the de Haan class.

Let $\omega_{d-1}=2\pi^{d/2}/\Gamma(d/2)$
be the surface area of the unit sphere
in $\RR^d$.

\begin{theorem}[\cite{MR4039012}, Theorems~3.4 and 3.9]
\label{th:GRT}
Suppose that $\psi\in\Pi^\infty_\ell$.
Then
\begin{equation}\label{eq:GRT-small}
    \frac{p(t,x)}{t|x|^{-d}\ell(1/|x|)}
    \to\frac{1}{\omega_{d-1}}
    \quad\text{as } |x|\to0,\quad t\psi(1/|x|)\to0.
\end{equation}

If, in addition, $\ell$ is bounded at infinity,
then
\begin{equation}\label{eq:GRT-large}
    \frac{p(t,x)}
    {t|x|^{-d}\ell(1/|x|)e^{-t\psi(1/|x|)}}
    \to\frac{1}{\omega_{d-1}}
    \quad\text{as } t\downarrow0,\quad t\psi(1/|x|)\to\infty.
\end{equation}
\end{theorem}

In the second limit, $t$ still tends to zero
but is large relative to the characteristic
time $1/\psi(1/|x|)$.

\noindent\textit{Example}~\ref{ex:geometric-stable} (continued).
By Theorem~\ref{th:GRT}, in both limiting regimes
\eqref{eq:GRT-small} and \eqref{eq:GRT-large}, we have
\[
    p(t,x)\sim
    \frac{\alpha t}{\omega_{d-1}}
    |x|^{\alpha t-d}
\]
for $\psi(r)=\log(1+r^\alpha)$ with $0<\alpha\le2$, and
\[
    p(t,x)\sim
    \frac{t}
    {\omega_{d-1}|x|^d\bigl(\log(1/|x|)\bigr)^{1+t}}
\]
for $\psi_2$.\hfill$\square$

As in Theorem~\ref{th:rv-converse},
the first asymptotic admits a converse.
\begin{theorem}[\cite{MR4039012}, Theorems~3.5 and 3.6]
\label{th:dehaan-converse}
Assume that $X$ has no Gaussian component and
let $\ell\in\mathrm{RV}_0^\infty$.
The following assertions are equivalent:
\begin{enumerate}
\item[\textup{(i)}]
    $\psi\in\Pi^\infty_\ell$.

\item[\textup{(ii)}]
    \[
        \frac{p(t,x)}{t|x|^{-d}\ell(1/|x|)}
        \to\frac{1}{\omega_{d-1}}
        \quad\text{as } |x|\to0,\quad t\psi(1/|x|)\to0.
    \]

\item[\textup{(iii)}]
    \[
        \frac{r^d \nu(r)}{\ell(1/r)}
        \to \frac{1}{\omega_{d-1}},
        \qquad r\downarrow0.
    \]
\end{enumerate}

If $\ell\in\mathrm{RV}_0^0$, the same equivalence holds with
$\psi\in\Pi^0_\ell$ in \textup{(i)}, $|x|\to\infty$ in \textup{(ii)},
and $r\to\infty$ in \textup{(iii)}.
\end{theorem}

If the limit in \textup{(ii)} or \textup{(iii)} is $c\in(0,\infty)$,
then $\psi\in\Pi^\infty_{c\omega_{d-1}\ell}$.
The corresponding statement holds at zero.

For bounded auxiliary functions $\ell$,
Grzywny, Ryznar, and Trojan also obtained
two-sided estimates valid for all sufficiently
small $t$ and $|x|$.

\begin{theorem}[\cite{MR4039012}, Theorem~5.7]
\label{th:GRT-est}
Suppose that $\psi\in\Pi^\infty_\ell$ and
$\ell$ is bounded at infinity.
There exist $r_0,t_0>0$ such that
\begin{equation}\label{eq:GRT-est}
    p(t,x)\asymp
    t|x|^{-d}\ell(1/|x|)
    e^{-t\psi(1/|x|)}
\end{equation}
for $0<t<t_0$ and $0<|x|\le r_0$.
The comparison constants and $r_0,t_0$ may
depend on $d$, $X$, and $\ell$.
\end{theorem}

This estimate covers both limiting cases of
Theorem~\ref{th:GRT}, as well as intermediate
values of $t\psi(1/|x|)$.

\noindent\textit{Example}~\ref{ex:geometric-stable} (continued).
For the geometric stable process, Theorem~\ref{th:GRT-est} gives
\[
    p(t,x)\asymp t|x|^{\alpha t-d},
    \qquad 0<t<t_0,\quad 0<|x|\le r_0,
\]
for some $r_0,t_0>0$.

For fixed $t>d/\alpha$, however, the right-hand side tends
to zero as $|x|\to0$, whereas $p(t,x)\to p(t,0)>0$.

For $0<\alpha<2$ and any $T>0$, we have
\[
    p(t,x)\asymp_{d,\alpha,T}
    t\bigl(1\vee |x|^{\alpha t-d}\bigr)
    \left(\log(2|x|^{-\alpha})\wedge\frac{1}{|t-d/\alpha|}\right),
\]
uniformly for $0<t\le T$ and $0<|x|\le1$. At the critical time
$t=d/\alpha$, the minimum is understood to be $\log(2|x|^{-\alpha})$.

Indeed, put $z=|x|^\alpha$ and $s=t-d/\alpha$.
Since $z^s\asymp_{d,\alpha,T}\int_z^{2z} u^{s-1}\,du$,
the global estimate in terms of incomplete gamma functions
in \cite[Example~3, p.~7255]{MR4039012} gives
\[
    \frac{p(t,x)}{t}\asymp_{d,\alpha,T}
    \int_z^2 u^{s-1}\,du
    =(2^s\vee z^s)\int_0^{\log(2/z)} e^{-|s|v}\,dv.
    \tag*{$\square$}
\]

\subsection{The critical index \texorpdfstring{$2$}{2}}
\label{sec:index-two}

By Theorem~\ref{th:BGR-characterization},
the existence of an upper weak scaling index
$\beta<2$ is necessary for the two-sided estimates
in \eqref{eq:freeheat}.
This condition fails when
$\psi\in\mathrm{RV}_2^\infty$.
In this case,
\[
    r^d\nu(r)=o(h(r)),\qquad r\downarrow0.
\]
Indeed, by \eqref{eq:LK} and monotonicity of $\nu$,
\[
\begin{aligned}
    4\psi(1/r)-\psi(2/r)
    &=2\int_{\RR^d}(1-\cos(z_1/r))^2\nu(z)\,dz\\
    &\ge c_d r^d\nu(r),
\end{aligned}
\]
where $c_d=2\int_{B_1}(1-\cos z_1)^2\,dz>0$.
The left-hand side is $o(\psi(1/r))$ by regular variation,
so the claim follows from \eqref{eq:Pruitt}.

For subordinate Brownian motions, Mimica \cite{MR3570240}
obtained two-sided estimates that account for both jump
and Gaussian-type contributions. To state these estimates,
let $B$ be Brownian motion with characteristic
exponent $|\xi|^2$, and let $S$ be an independent
driftless subordinator with Laplace exponent $\phi$;
see \cite{MR2978140} for background on subordination.
The process $X_t=B_{S_t}$ has characteristic
exponent $\psi(r)=\phi(r^2)$.

To describe the jump term in the estimates of Mimica,
we use the function
\begin{equation}\label{eq:critical-F}
    \mathfrak h_\phi(\lambda)
    =\phi(\lambda)-\lambda\phi'(\lambda),
    \qquad \lambda>0.
\end{equation}
This function may be much smaller than $\phi$
when $\phi$ grows almost linearly.
For $b,t>0$ and $x\ne0$, set
\[
    \mathcal Q_b(t,x)
    =t|x|^{-d}\mathfrak h_\phi(|x|^{-2})
    \vee
    [h^{-1}(1/t)]^{-d}
    \exp\left(-\frac{b|x|^2}{[h^{-1}(1/t)]^2}\right).
\]

We state the global version of
\cite[Theorem~1.2]{MR3570240}.

\begin{theorem}\label{th:critical-mimica}
Suppose that for some $0<\gamma\le\delta<2$ and $0<c\le1\le C$,
\[
    \mathfrak h_\phi
    \in\mathrm{WLSC}(\gamma,0,c)
    \cap\mathrm{WUSC}(\delta,0,C).
\]
Then, for every $t>0$,
\[
    p(t,x)\asymp_{d,\gamma,\delta,c,C}
    [h^{-1}(1/t)]^{-d},
    \qquad x=0\text{ or }t\psi(1/|x|)\ge1.
\]
There exist positive constants $c_1,c_2,a_L,a_U$,
depending only on $d,\gamma,\delta,c,C$, such that
\begin{equation}\label{eq:critical-Mimica}
    c_1\mathcal Q_{a_L}(t,x)
    \le p(t,x)
    \le c_2\mathcal Q_{a_U}(t,x)
\end{equation}
whenever $t>0$, $x\ne0$, and $t\psi(1/|x|)\le1$.
\end{theorem}

The formulation with $h^{-1}$ follows from the one with
$\phi^{-1}$. Indeed, since the subordinator is driftless,
\[
    \phi(\lambda)=\int_1^\infty
    \mathfrak h_\phi(\lambda s)\,\frac{ds}{s^2},
    \qquad \lambda>0.
\]
Thus weak lower scaling of $\mathfrak h_\phi$ implies weak lower
scaling of $\phi$ with the same index and constant. By
\eqref{eq:Pruitt} and weak lower scaling,
\[
    h^{-1}(1/t)\asymp_{d,\gamma,c}
    [\phi^{-1}(1/t)]^{-1/2},\qquad t>0.
\]
The exponential constants in \eqref{eq:critical-Mimica}
may therefore be adjusted accordingly.

\noindent\textit{Example}~\ref{ex:relativistic} (continued).
For the relativistic $\alpha$-stable process with $0<\alpha<2$
and mass $m>0$, we have $\phi(\lambda)=(\lambda+m^{2/\alpha})^{\alpha/2}-m$.
Since $\mathfrak h_\phi(\lambda)\sim
\frac{\alpha(2-\alpha)}8 m^{1-4/\alpha}\lambda^2$ as $\lambda\downarrow0$,
the global upper scaling condition in Theorem~\ref{th:critical-mimica}
fails.

Budnik, Grzywny, and Sztonyk
\cite[Theorem~A.2]{BudnikGrzywnySztonyk2026}
obtained sharp estimates for this process.
Put
\[
    H(\theta)=m-(m^{2/\alpha}-|\theta|^2)^{\alpha/2},
    \qquad |\theta|<m^{1/\alpha}.
\]
For $t>0$ and $x\in\RR^d$, let $\theta=\theta(t,x)$ be the unique
solution of $\nabla H(\theta)=x/t$ and set
\[
    F(t,x)=\frac{\exp\{tH(\theta)-\langle\theta,x\rangle\}}
    {(2\pi t)^{d/2}\sqrt{\det D^2H(\theta)}}.
\]
Then, for $t\ge1$ and $x\in\RR^d$,
\[
    p(t,x)\asymp_{d,\alpha,m}
    \begin{cases}
        F(t,x), & |x|\le t^{2/\alpha},\\[4pt]
        t|x|^{-(d+\alpha+1)/2}e^{mt-m^{1/\alpha}|x|},
            & |x|>t^{2/\alpha}.
    \end{cases}
\]
Moreover, $p(t,x)\sim F(t,x)$ as $t\to\infty$ and
$|x|=o(t^{2/\alpha})$.
For $x=0$, this recovers the large-time asymptotic in
Example~\ref{ex:relativistic}.\hfill$\square$

\begin{example}\label{ex:conjugate-geometric}
Following \cite[Example~1.6]{MR3570240}, consider
the \emph{conjugate geometric stable process}
with
\[
    \phi(\lambda)
    =\frac{\lambda}{\log(1+\lambda^{\beta/2})},
\]
where $0<\beta<2$.
The subordinator has no drift, and
\[
    \psi(r)\sim\frac{r^2}{\beta\log r},
    \qquad r\to\infty.
\]
A direct calculation gives
\[
    \mathfrak h_\phi(\lambda)\sim
    \begin{cases}
        \dfrac{\beta}{2}\lambda^{1-\beta/2},
            & \lambda\downarrow0,\\[6pt]
        \dfrac{2\lambda}{\beta(\log\lambda)^2},
            & \lambda\to\infty.
    \end{cases}
\]
Thus the assumptions of Theorem~\ref{th:critical-mimica} hold.
For $t=1/\phi(|x|^{-2})$, we have
\[
    p(t,x)\asymp |x|^{-d},
\]
whereas
\[
    t|x|^{-d}\mathfrak h_\phi(|x|^{-2})
    \sim\frac{|x|^{-d}}{2\log(1/|x|)},
    \qquad |x|\to0.
\]
Hence the Gaussian-type term in \eqref{eq:critical-Mimica}
cannot be omitted.\hfill$\square$
\end{example}

Theorem~\ref{th:critical-mimica} concerns subordinate
Brownian motions and does not provide a characterization
for general unimodal L\'evy processes.

Kim and Mimica \cite{MR3811701} obtained sharp asymptotics
for a broader class of unimodal L\'evy processes.
For a differentiable characteristic
exponent $\psi$, we set
\begin{equation}\label{eq:critical-g}
    \mathfrak g_\psi(r)=\psi(r)-\frac r2\psi'(r),
    \qquad r>0.
\end{equation}
For subordinate Brownian motions,
$\mathfrak g_\psi(r)=\mathfrak h_\phi(r^2)$.
Note that the Gaussian component of $\psi$
does not contribute to $\mathfrak g_\psi$.

\begin{theorem}[\cite{MR3811701}, Theorem~1.4]
\label{th:critical-KM}
If $\psi$ is differentiable on $(0,\infty)$ and $\mathfrak g_\psi\in\mathrm{RV}_2^\infty$,
\begin{equation}\label{eq:critical-KM}
    \frac{p(t,x)}{t|x|^{-d}\mathfrak g_\psi(1/|x|)}
    \to\frac{4d}{\omega_{d-1}}
    \quad\text{as } |x|\to0,\quad
    \frac{t\psi(1/|x|)^2}{\mathfrak g_\psi(1/|x|)}\to0.
\end{equation}
Moreover,
\[
    \nu(r)\sim\frac{4d}{\omega_{d-1}}
    r^{-d}\mathfrak g_\psi(1/r),
    \qquad r\downarrow0.
\]
\end{theorem}

\noindent\textit{Example}~\ref{ex:conjugate-geometric}
(continued).
In this example,
\[
    \mathfrak g_\psi(r)\sim
    \frac{r^2}{2\beta(\log r)^2},
    \qquad r\to\infty.
\]
Consequently,
\[
    \frac{\psi(r)^2}{\mathfrak g_\psi(r)}
    \sim\frac{2}{\beta}r^2.
\]
By Theorem~\ref{th:critical-KM},
\[
    p(t,x)\sim
    \frac{2d}{\beta\omega_{d-1}}
    \frac{t}{|x|^{d+2}\log^2(1/|x|)}
\]
as $|x|\to0$ and $t/|x|^2\to0$.\hfill$\square$

\begin{example}[A continuous mixture of stable exponents]
\label{ex:stable-mixture}
Consider
\[
    \nu(r)=\int_0^2\LevyConst{\alpha}r^{-d-\alpha}\,d\alpha,
    \qquad r>0.
\]
Clearly, $\nu$ is decreasing. Since
$\LevyConst{\alpha}\asymp_d\alpha(2-\alpha)$ by \eqref{eq:Adalpha},
condition \eqref{eq:levyint} follows by polar integration.

By \eqref{eq:LK} and Tonelli's theorem, the corresponding pure-jump
unimodal process has characteristic exponent
\[
    \psi(r)=\int_0^2 r^\alpha\,d\alpha
    =\frac{r^2-1}{\log r},\qquad r>0,\quad r\ne1,
\]
with $\psi(0)=0$ and $\psi(1)=2$.

A direct calculation gives
\[
    \mathfrak g_\psi(r)=\frac{r^2-1-2\log r}{2(\log r)^2}
    \sim\frac{r^2}{2(\log r)^2},\qquad r\to\infty.
\]
Thus Theorem~\ref{th:critical-KM} gives the same asymptotic
for $p(t,x)$ as in Example~\ref{ex:conjugate-geometric}
with $\beta=1$.\hfill$\square$
\end{example}

Two-sided heat kernel estimates beyond the class
of subordinate Brownian motions were obtained by
Bae, Kang, Kim, and Lee
\cite[Theorem~1.4]{MR4021238}.
Their off-diagonal estimates involve a jump term
and an additional exponential term.

For isotropic unimodal L\'evy processes, it would be useful
to have necessary and sufficient conditions on $h$, $K$, and $\nu$
for estimates of this form to hold, in the spirit of
Theorem~\ref{th:BGR-characterization}.

A converse to Theorem~\ref{th:critical-KM},
similar to the result in Theorem~\ref{th:rv-converse},
would also be of interest.

\section{Whole-space potential kernels}\label{sec:whole-green}

Recall that $X$ is a unimodal L\'evy
process with unbounded characteristic exponent.

For a Borel set $A\subset\RR^d$, the
\emph{potential measure}
\[
    U(A)=\int_0^\infty \PP^0(X_t\in A)\,dt
        =\EE^0\int_0^\infty\mathbf1_A(X_t)\,dt
\]
gives the expected total time spent in $A$.
By Tonelli's theorem,
\[
    U(A)=\int_A G(x)\,dx,
    \qquad
    G(x)=\int_0^\infty p(t,x)\,dt.
\]
We call $G$ the \emph{potential kernel} of $X$.
By translation invariance, $G(y-x)$ is the
\emph{Green function} of the whole space.

We mainly consider dimensions $d\ge3$, where $X$ is transient
and $U$ is finite on compact sets. The lower bound in
Proposition~\ref{th:potential-GK} holds in every dimension.

\subsection{Universal bounds and estimates under weak scaling}

Grzywny and Kwa\'snicki obtained the following universal bounds for $G$.

\begin{proposition}[\cite{MR3729529}, Theorem~1.2]
\label{th:potential-GK}
For $d\ge1$,
\[
    G(x)\ge c_d\frac{\nu(x)}{h(|x|)^2},\qquad x\ne0.
\]
For $d\ge3$,
\[
    G(x)\le C_d\frac{K(|x|)}{|x|^d h(|x|)^2},\qquad x\ne0.
\]
\end{proposition}

Integrating the first inequality in \eqref{eq:universal-off}
over $t>0$ gives the lower bound.

For $d\ge3$, the upper bound in Proposition~\ref{th:potential-GK}
refines Grzywny's estimate \cite[Theorem~3]{MR3225805},
which by \eqref{eq:Pruitt} can be written as
\[
    G(x)\le\frac{C_d}{|x|^d h(|x|)},\qquad x\ne0.
\]
The two bounds in Proposition~\ref{th:potential-GK} are comparable
uniformly in $x\ne0$ if and only if
\[
    r^d\nu(r)\ge cK(r),\qquad r>0,
\]
for some $c>0$. For the standard isotropic $\alpha$-stable process,
$0<\alpha<2$, this condition holds and the bounds give
\[
    G(x)\asymp_{d,\alpha}|x|^{\alpha-d},\qquad x\ne0.
\]

As noted in \cite[Remark~1.4(g)]{MR3729529}, for $d\ge3$ we can
integrate the upper bound in Proposition~\ref{th:potential-GK}
over $B_r$ to obtain
\[
    U(B_r)\le C_d\int_0^r\frac{K(s)}{s h(s)^2}\,ds
    =\frac{C_d}{2h(r)},
\]
where we used $-sh'(s)=2K(s)$ and $h(0+)=\infty$.

The matching lower bound holds in every dimension.
Indeed, letting $R\to\infty$ in \eqref{eq:universal-tail}
and integrating over $t>0$, we obtain
\[
    U(B_r)\ge\int_0^\infty (1-C_d t h(r))_+\,dt
    =\frac{1}{2C_d h(r)}.
\]
See also \cite[(2.6), p.~12]{MR3729529}.

Together with \eqref{eq:Pruitt}, the preceding bounds give
\eqref{eq:potential-ball} below. Under weak lower scaling
of $\psi$ with a positive index, Grzywny also obtained
two-sided pointwise estimates for $G$.

\begin{theorem}[{\cite[Proposition~2 and Theorem~3]{MR3225805}}]
\label{th:potential-ball}
Assume $d\ge3$. For every $r>0$,
\begin{equation}\label{eq:potential-ball}
    U(B_r)
    \asymp_d\frac1{\psi(1/r)}
    \asymp_d\frac1{h(r)}
    \asymp_d V(r)^2.
\end{equation}
If $\psi\in\mathrm{WLSC}(\alpha,\theta,c_*)$
with $\alpha>0$, then there exists
$b=b(d,\alpha,c_*)\in(0,1)$ such that
\[
    G(x)\asymp_{d,\alpha,c_*}\frac1{|x|^d h(|x|)},
    \qquad x\ne0,\quad\theta |x|\le b.
\]
\end{theorem}

The lower bound for $G$ in Theorem~\ref{th:potential-ball}
characterizes weak lower scaling of $\psi$ with a positive index.
For pure-jump processes, this is due to Grzywny, Ryznar,
and Trojan \cite[Theorem~5.11 and Remark~6]{MR4039012}.

\begin{theorem}\label{th:green-wlsc}
Assume $d\ge3$. The following conditions are equivalent.
\begin{enumerate}
\item[\textup{(i)}]
There exist $C,R>0$ such that
\[
    G(x)\ge\frac{C}{|x|^d h(|x|)},\qquad 0<|x|\le R.
\]
\item[\textup{(ii)}]
$\psi\in\mathrm{WLSC}(\alpha,\theta,c)$
for some $\alpha>0$, $\theta\ge0$, and $c\in(0,1]$.
\end{enumerate}
The equivalence also holds with $R=\infty$ in \textup{(i)}
and $\theta=0$ in \textup{(ii)}.
\end{theorem}

\begin{proof}
Theorem~\ref{th:potential-ball} gives (ii) $\Rightarrow$ (i).
Conversely, (i) and Proposition~\ref{th:potential-GK} give
$K(r)\ge (C/C_d)h(r)$ for $0<r\le R$, so (ii) follows
from Subsection~\ref{sec:scales}.
\end{proof}

\subsection{Sharp asymptotics}
\label{sec:green-asymptotics-rv}

Cygan, Grzywny, and Trojan obtained sharp asymptotics for
$U(B_r)$ under regular variation of $\psi$. When the index
is positive, they also obtained pointwise asymptotics for $G$.

\begin{theorem}[{\cite[Theorems~8 and 9, Corollaries~3 and 4]{MR3646773}}]
\label{th:green-rv}
Let $d\ge3$ and $\alpha\in[0,2]$.
If $\psi\in\mathrm{RV}_\alpha^\infty$, then
\begin{equation}\label{eq:green-ball-rv-infty}
    \psi(1/r)U(B_r)\to\BallConst{\alpha},\qquad r\downarrow0.
\end{equation}
If, in addition, $\alpha>0$, then
\begin{equation}\label{eq:green-density-rv-infty}
    |x|^d\psi(1/|x|)G(x)\to\RieszConst{\alpha},\qquad |x|\to0.
\end{equation}

If $\psi\in\mathrm{RV}_\alpha^0$, then
\begin{equation}\label{eq:green-ball-rv-zero}
    \psi(1/r)U(B_r)\to\BallConst{\alpha},\qquad r\to\infty.
\end{equation}
If, in addition, $\alpha>0$, then
\begin{equation}\label{eq:green-density-rv-zero}
    |x|^d\psi(1/|x|)G(x)\to\RieszConst{\alpha},\qquad |x|\to\infty.
\end{equation}
For $\alpha>0$, $\RieszConst{\alpha}$ is given by \eqref{eq:Adalpha}.
We have
\[
    \begin{aligned}
    \BallConst{\alpha}
    &=2^{-\alpha}\frac{\Gamma((d-\alpha)/2)}
          {\Gamma(d/2)\Gamma(1+\alpha/2)}, &&0\le\alpha\le2,\\
    \RieszConst{\alpha}
    &=\frac{\alpha}{\omega_{d-1}}\BallConst{\alpha}, &&0<\alpha\le2.
    \end{aligned}
\]
In particular, $\BallConst{0}=1$.
\end{theorem}

The following example illustrates a feature of the critical index $2$.

\noindent\textit{Example}~\ref{ex:truncated-stable} (continued).
Let $d\ge3$. For the truncated stable process,
$K(r)=h(r)=K(1)r^{-2}$ for $r\ge1$.
By isotropy and dominated convergence in \eqref{eq:LK},
$\psi(u)\sim K(1)u^2/(2d)$ as $u\downarrow0$.
By \eqref{eq:green-density-rv-zero},
\[
    G(x)\sim\frac{2d\,\RieszConst{2}}{K(1)}|x|^{2-d},
    \qquad |x|\to\infty.
\]
Thus the upper bound in Proposition~\ref{th:potential-GK}
has the correct order at infinity, whereas the lower bound
vanishes for $|x|\ge1$.\hfill$\square$

\noindent\textit{Example}~\ref{ex:stable-semistable} (continued).
For the standard isotropic $\alpha$-stable process with $d>\alpha$,
the Riesz potential formula gives
\[
    G(x)=\frac{\Gamma((d-\alpha)/2)}
        {2^\alpha\pi^{d/2}\Gamma(\alpha/2)}|x|^{\alpha-d}
        =\RieszConst{\alpha}|x|^{\alpha-d},\qquad x\ne0.
\]
Integrating over $B_r$, we obtain $U(B_r)=\BallConst{\alpha}r^\alpha$
for every $r>0$.\hfill$\square$

\noindent\textit{Example}~\ref{ex:power-log} (continued).
Let $d\ge3$ and put $r=|x|$. By Theorem~\ref{th:green-rv},
\[
    \begin{aligned}
    G(x)&\sim\RieszConst{\alpha}r^{\alpha-d}\log^{-\beta}(e+r),\\
    U(B_r)&\sim\BallConst{\alpha}r^\alpha\log^{-\beta}(e+r),
    \end{aligned}
\]
both as $r\downarrow0$ and as $r\to\infty$.\hfill$\square$

The pointwise asymptotics \eqref{eq:green-density-rv-infty} and
\eqref{eq:green-density-rv-zero} hold for $d\ge3$.
For pure-jump processes, Grzywny, Ryznar, and Trojan
\cite[Theorems~3.13 and 3.14]{MR4039012} proved the converses
for $d\ge6$ using the Drasin--Shea--Jordan Tauberian theorem.

\begin{proposition}\label{prop:green-rv-converse}
Assume $d\ge6$. If
\[
    \lim_{|x|\to0}|x|^d\psi(1/|x|)G(x)
\]
exists and belongs to $(0,\infty)$, then
$\psi\in\mathrm{RV}_\alpha^\infty$ for some $\alpha\in(0,2]$.
The same assertion holds with zero and infinity interchanged.
In either case the limit equals $\RieszConst{\alpha}$.
\end{proposition}

\begin{proof}
By \cite[Theorems~3.13 and 3.14]{MR4039012}, it suffices to
consider $a>0$. Since $\psi(u)\sim au^2$ as $u\to\infty$,
the assertion for $|x|\to0$ follows from
\eqref{eq:green-density-rv-infty}.

For the assertion at infinity, let $S$ be an independent
subordinator with Laplace exponent
\[
    \phi(s)=\frac{\sqrt{1+4s}-1}{2}.
\]
Then $Y_t=X_{S_t}$ is a pure-jump unimodal L\'evy process with
unbounded characteristic exponent
$\widetilde\psi=\phi\circ\psi\sim\psi$ at zero.

Since
\[
    \frac1{\phi(s)}=\frac1s+\frac1{1+\phi(s)},
\]
uniqueness of Laplace transforms and subordination give
\[
    \widetilde G(x)=G(x)+\widetilde G_1(x),
\]
where $\widetilde G$ and $\widetilde G_1$ are the potential
kernel and the $1$-resolvent density of $Y$, respectively.
By radial monotonicity,
\[
    |B_{|x|}|\widetilde G_1(x)\le1.
\]
Thus, as $|x|\to\infty$,
\[
    |x|^d\psi(1/|x|)G(x)\to c
    \quad\Longrightarrow\quad
    |x|^d\widetilde\psi(1/|x|)\widetilde G(x)\to c.
\]
By \cite[Theorem~3.14]{MR4039012},
$\widetilde\psi\in\mathrm{RV}_\alpha^0$ for some $\alpha\in(0,2]$,
and hence so is $\psi$. The value of the limit follows from
\eqref{eq:green-density-rv-zero}.
\end{proof}

\phantomsection\label{sec:green-asymptotics-dehaan}

For $\alpha=0$, \eqref{eq:green-ball-rv-infty} and
\eqref{eq:green-ball-rv-zero} give $U(B_r)\sim1/\psi(1/r)$
at the respective endpoints. Since $U(B_{\lambda r})\sim U(B_r)$
for every fixed $\lambda>1$, a finer analysis is needed to
determine the asymptotics of the difference. For sharp asymptotics
of this difference and of $G$, we return to the de Haan
conditions of Subsection~\ref{sec:slowly-varying}.

Grzywny, Ryznar, and Trojan
\cite[Theorem~3.10, Corollary~3.11, and Proposition~3.12]{MR4039012}
obtained the following results for pure-jump processes.

\begin{theorem}
\label{th:green-dehaan}
Assume $d\ge3$.
If $\psi\in\Pi_\ell^\infty$, then
\begin{equation}\label{eq:green-density-dehaan-infty}
    \frac{|x|^d\psi(1/|x|)^2G(x)}{\ell(1/|x|)}
    \to\frac1{\omega_{d-1}},\qquad |x|\to0.
\end{equation}
Moreover, for every $\lambda>1$,
\begin{equation}\label{eq:green-annulus-dehaan}
    \frac{\psi(1/r)^2}{\ell(1/r)}
    \bigl(U(B_{\lambda r})-U(B_r)\bigr)
    \to\log\lambda,\qquad r\downarrow0.
\end{equation}

If $\psi\in\Pi_\ell^0$, then
\begin{equation}\label{eq:green-density-dehaan-zero}
    \frac{|x|^d\psi(1/|x|)^2G(x)}{\ell(1/|x|)}
    \to\frac1{\omega_{d-1}},\qquad |x|\to\infty.
\end{equation}
\end{theorem}

\begin{proof}
It remains to prove \eqref{eq:green-density-dehaan-zero} when $a>0$.
Let $Y$ be as in the proof of Proposition~\ref{prop:green-rv-converse}.
Since $\phi'(0+)=1$, we have $\widetilde\psi\in\Pi_\ell^0$ and
$\widetilde\psi\sim\psi$ at zero.
By \cite[Proposition~3.12]{MR4039012},
\eqref{eq:green-density-dehaan-zero} holds for $Y$.
In particular,
\[
    \frac{\widetilde G(x-y)}{\widetilde G(x)}\to1,
    \qquad |x|\to\infty,
\]
for every fixed $y\in\RR^d$. By the resolvent identity,
\[
    \frac{G(x)}{\widetilde G(x)}
    =\int_{\RR^d}
    \frac{\widetilde G(x-y)}{\widetilde G(x)}
    \widetilde G_1(y)\,dy\le1.
\]
Since $\int_{\RR^d}\widetilde G_1(y)\,dy=1$, Fatou's lemma
gives $G(x)\sim\widetilde G(x)$.
\end{proof}

\noindent\textit{Example}~\ref{ex:geometric-stable} (continued).
Let $d\ge3$. For the geometric stable process, $0<\alpha\le2$,
we have $\psi(u)\sim\alpha\log u$ as $u\to\infty$ and
$\ell(u)=\alpha$. By \eqref{eq:green-ball-rv-infty},
\eqref{eq:green-density-dehaan-infty}, and
\eqref{eq:green-annulus-dehaan}, for every fixed $\lambda>1$,
as $r=|x|\downarrow0$,
\[
    \begin{aligned}[b]
    U(B_r)&\sim\frac1{\alpha\log(1/r)},\\
    U(B_{\lambda r})-U(B_r)&\sim\frac{\log\lambda}{\alpha\log^2(1/r)},\\
    G(x)&\sim\frac1{\alpha\omega_{d-1}r^d\log^2(1/r)}.
    \end{aligned}
    \tag*{$\square$}
\]

\noindent\textit{Example}~\ref{ex:stable-mixture} (continued).
Since
\[
    \frac1{\psi(r)}=\frac{\log(1/r)}{1-r^2}
    =\log(1/r)+o(1),\qquad r\downarrow0,
\]
the process is transient in every dimension by the
Chung--Fuchs criterion \cite{MR1739520}. Moreover, for every $\lambda>0$,
\[
    \lim_{r\downarrow0}
    \frac{\psi(\lambda r)-\psi(r)}{\psi(r)^2}
    =\log\lambda.
\]
Thus $\psi\in\Pi_\ell^0$ with $\ell=\psi^2$.
By \cite[Proposition~3.12]{MR4039012}, for every $d\ge1$,
\[
    G(x)\sim\frac1{\omega_{d-1}|x|^d},\qquad |x|\to\infty.
    \tag*{$\square$}
\]

\section{Exit times and survival probabilities}\label{sec:exit}
We now turn to open subsets of $\RR^d$.
Recall that $V$ is the renewal function of the
ascending ladder-height process of the
one-dimensional projection
$Y_t=\langle X_t,e\rangle$.

For a half-space with inward unit normal $e$,
the exit problem for $X$ reduces to an exit
problem for $Y$ on the half-line.
For $C^{1,1}$ sets, we use interior and exterior
tangent balls and barriers constructed from $V$.

The log-concavity of $V$ (Proposition~\ref{prop:Vlogconc})
implies the regularity condition (H) on $V'$ used in
\cite{MR3350043}. Our new estimates for mean exit times and
survival probabilities require neither weak lower nor weak
upper scaling of $\psi$.

We first recall the relevant one-dimensional
results and then consider balls, complements of
closed balls, annuli, and more general $C^{1,1}$ sets.
Table~\ref{tab:exit-survival} summarizes the estimates.
\begin{table}[!ht]
\centering
\caption{Exit times and survival probabilities.}
\label{tab:exit-survival}
\small
\renewcommand{\arraystretch}{1.2}
\begin{tabular}{@{}>{\raggedright\arraybackslash}p{.26\linewidth}>{\raggedright\arraybackslash}p{.34\linewidth}>{\raggedright\arraybackslash}p{.31\linewidth}@{}}
\toprule
Set & Range & Result \\
\midrule
\multicolumn{3}{@{}l}{\textbf{Mean exit times and moments}} \\
Balls & $d\ge1$, $p>-1$ & Proposition~\ref{prop:exitball} and
Corollary~\ref{cor:moments} (two-sided) \\
Bounded $C^{1,1}$ sets & $d\ge1$ & Theorem~\ref{th:exit-domain} (two-sided) \\
Annuli & $p>0$, $d\ge1$, two-sided if $d\ge3$ or $R-r\le r$ &
Corollary~\ref{cor:annular-moments} \\
\midrule
\multicolumn{3}{@{}l}{\textbf{Survival probabilities}} \\
Open sets $D\subsetneq\RR^d$ & $d\ge1$, $t>0$ & Proposition~\ref{prop:survival-univ} (lower bound) \\
$C^{1,1}$ sets & $d\ge1$, $0<t\le V(r)^2$ & Theorem~\ref{th:survival-C11-short} (two-sided) \\
Bounded $C^{1,1}$ sets & $d\ge1$, $t>0$, global WLSC and WUSC
with indices $0<\alpha\le\beta<2$ &
\cite[Theorem~4.5]{MR3249349} (two-sided) \\
Balls & $d\ge1$, $t>0$ & Proposition~\ref{prop:survival-ball-lower} (two-sided) \\
Complements of closed balls & $d\ge1$, $t>0$ & Proposition~\ref{prop:exterior-survival-upper} (upper bound) \\
Complements of closed balls & $0<t\le V(R)^2$ if $d=1,2$,
$t>0$ if $d\ge3$ & Theorem~\ref{cor:exterior-survival} (two-sided) \\
Never hitting a closed ball & $d\ge3$ & Theorem~\ref{cor:exterior-survival}, \eqref{eq:avoid} \\
Annuli & $d\ge1$, $t>0$, two-sided if $d\ge3$ or $R-r\le r$ &
Theorem~\ref{th:annular-survival} \\
\bottomrule
\end{tabular}
\end{table}

\subsection{Exit and survival on the line}
\label{sec:one-dimensional}

In this subsection, $Y$ denotes an \emph{arbitrary symmetric}
L\'evy process on $\RR$ with unbounded characteristic exponent,
and $V$ is the renewal function of its ascending ladder-height
process, with the normalization of Subsection~\ref{sec:renewal}.

For an open set $I\subset\RR$, we write
\[
    \tau_I=\inf\{t\ge0:Y_t\notin I\}.
\]
The probability $\PP^x$ and expectation $\EE^x$
refer to $Y$ starting at $x$.

\begin{theorem}[\cite{MR3007664}, Proposition~3.5]
\label{th:interval}
There is an absolute constant $c>0$ such that,
for every $R>0$ and $0<x<R$,
\begin{equation}\label{eq:interval}
    cV(x\wedge(R-x))V(R)
    \le\EE^x\tau_{(0,R)}
    \le V(x\wedge(R-x))V(R).
\end{equation}
\end{theorem}

\begin{theorem}[\cite{MR3007664}, Proposition~3.7]
\label{th:one-sided-exit}
There is an absolute constant $c>0$ such that,
for every $R>0$ and $0<x<R$,
\begin{equation}\label{eq:1Dexit}
    c\frac{V(x)}{V(R)}
    \le\PP^x\bigl(\tau_{(0,R)}<\tau_{(0,\infty)}\bigr)
    \le\frac{V(x)}{V(R)}.
\end{equation}
\end{theorem}

The event in \eqref{eq:1Dexit} is
$\{Y_{\tau_{(0,R)}}\ge R\}$. In the proof of
Proposition~\ref{prop:lower}, we apply the lower bound in
\eqref{eq:1Dexit} to a one-dimensional projection of $X$ to
estimate the probability of never hitting a closed ball.

\begin{theorem}[{\cite[(2.22)]{MR3350043}}]
\label{th:halfline-survival}
For every $x,t>0$,
\begin{equation}\label{eq:halfline-survival}
    \PP^x(\tau_{(0,\infty)}>t)
    \asymp 1\wedge\frac{V(x)}{\sqrt t},
\end{equation}
with absolute comparison constants.
\end{theorem}

The upper bound in \eqref{eq:halfline-survival} admits
an elementary proof with constant $2$. Given $t>0$, choose
$a>0$ such that $V(a)=\sqrt t$. This is possible since $V$
is continuous and unbounded, with $V(0)=0$.
If $0<x<a$, then by \eqref{eq:interval}, \eqref{eq:1Dexit}
and Markov's inequality,
\[
    \begin{aligned}
    \PP^x(\tau_{(0,\infty)}>t)
    &\le \frac{\EE^x\tau_{(0,a)}}{t}
    +\PP^x(\tau_{(0,a)}<\tau_{(0,\infty)})\\
    &\le V(x)\left(\frac{V(a)}{t}+\frac1{V(a)}\right)
    =\frac{2V(x)}{\sqrt t}.
    \end{aligned}
\]
For $x\ge a$ this bound is trivial.

Let $X$ be an \emph{isotropic} L\'evy process in $\RR^d$
with unbounded characteristic exponent. For any open
half-space $H$, applying \eqref{eq:halfline-survival} to
the projection of $X$ onto the inward normal gives
\[
    \PP^x(\tau_H>t)\asymp
    1\wedge\frac{V(\dist(x,H^c))}{\sqrt t},
    \qquad x\in H,\quad t>0,
\]
with the same absolute comparison constants.

\subsection{Mean exit times from balls and bounded
\texorpdfstring{$C^{1,1}$}{C1,1} sets}\label{subsec:exit_multi}

We return to unimodal L\'evy processes $X$
in $\RR^d$ with unbounded characteristic exponent.
The notation $\tau_D$ again refers to the first exit
time of $X$ from an open set $D$.
We write $\delta_D(x)=\dist(x,D^c)$ for $x\in D$.

For a bounded open set $D$ and a bounded measurable function
$f$ on $D$, the probabilistic solution of the Poisson problem
$\LL u=-f$ in $D$ with zero exterior data is given by
\[
    u(x)=\EE^x\int_0^{\tau_D}f(X_s)\,ds,
    \qquad x\in D.
\]
Thus
\[
    |u(x)|\le\|f\|_\infty\EE^x\tau_D.
\]
For $f\equiv1$ we recover the torsion function
$u(x)=\EE^x\tau_D$.

We begin with a lower bound for the survival probability
in an arbitrary open set. For processes without a Gaussian
component, this bound follows from Pruitt's maximal
inequality \cite[(3.2)]{MR632968}.

\begin{proposition}\label{prop:survival-univ}
There is a constant $C_d>0$, depending only on $d$,
such that for every open set $D\subsetneq\RR^d$,
$x\in D$, and $t>0$,
\begin{equation}\label{eq:survival-lower}
    \PP^x(\tau_D>t)\ge 1-C_dth(\delta_D(x)).
\end{equation}
\end{proposition}

\begin{proof}
Put $r=\delta_D(x)$. By L\'evy's maximal inequality
and \eqref{eq:universal-tail} with $R\to\infty$,
\[
    \begin{aligned}
    \PP^x(\tau_D\le t)
    &\le \PP^0\left(\sup_{0\le s\le t}|X_s|\ge r\right)\\
    &\le 2\PP^0(|X_t|\ge r)
    \le C_d t h(r).
    \end{aligned}
    \qedhere
\]
\end{proof}

\begin{remark}
By \eqref{eq:survival-lower} and \eqref{eq:Pruitt}, there is
a constant $c_d>0$, depending only on $d$, such that
\[
    \PP^x(\tau_D>t)\ge \frac12
    \qquad\text{for }0<t\le c_d V(\delta_D(x))^2.
\]
In particular,
\[
    \EE^x\tau_D\ge \frac{c_d}{2}V(\delta_D(x))^2.
    \tag*{$\square$}
\]
\end{remark}

We say that an open set $D\subset\RR^d$ is
\emph{$C^{1,1}$ at scale $r>0$} if at every point
$Q\in\partial D$ there are two balls of radius $r$,
one contained in $D$ and the other in $D^c$,
both tangent to $\partial D$ at $Q$.
For bounded domains, the existence of such an $r>0$ is
equivalent to the usual $C^{1,1}$ condition
\cite[Lemma~2.2]{MR2286038}.

The constant in the lower bound of
\cite[Theorem~4.1]{MR3350043} can be chosen to depend
only on the dimension.

\begin{proposition}\label{prop:exitball}
There is a constant $c_d>0$, depending only on $d$,
such that for every ball $B=B(z,R)$ and $x\in B$,
\begin{equation}\label{eq:uniformexit}
    c_dV(\delta_B(x))V(R)
    \le\EE^x\tau_B
    \le 2V(\delta_B(x))V(R).
\end{equation}
\end{proposition}

\begin{proof}
By Proposition~\ref{prop:Vlogconc} and
\cite[Lemma~7.1]{MR3350043}, condition $(H^*)$
of \cite{MR3350043} holds with constant $5$.
The result follows from
\cite[Theorem~4.1]{MR3350043}.
\end{proof}

By \eqref{eq:Pruitt}, the estimate in
Proposition~\ref{prop:exitball} can also be expressed
in terms of $h$:
\begin{equation}\label{eq:uniformexit-H}
    \EE^x\tau_{B_R}\asymp_d
    \frac{1}{\sqrt{h(\delta_{B_R}(x))h(R)}},
    \qquad x\in B_R,\ R>0.
\end{equation}
This confirms the conjecture stated in \cite[p.~158]{MR3350043}
for isotropic unimodal L\'evy processes with unbounded
characteristic exponent.

\noindent\textit{Examples}~\ref{ex:stable-semistable},
\ref{ex:relativistic} and
\ref{ex:truncated-stable} (continued).
For the standard isotropic $\alpha$-stable process,
\eqref{eq:kappa} and \eqref{eq:Vlaplace} give
\begin{equation}\label{eq:stable-V}
 \kappa(\lambda)=\lambda^{\alpha/2},\qquad
 V(r)=\frac{r^{\alpha/2}}{\Gamma(1+\alpha/2)}.
\end{equation}
In this case Getoor \cite[p.~75, (A)]{MR137148} obtained the exact formula
\[
 \EE^x\tau_{B_R}=
 \frac{\Gamma(d/2)}{2^\alpha\Gamma(1+\alpha/2)
 \Gamma((d+\alpha)/2)}(R^2-|x|^2)^{\alpha/2},
 \qquad |x|<R.
\]
At $\alpha=2$, this formula reduces to $(R^2-|x|^2)/(2d)$
for Brownian motion with generator $\Delta$.

For an arbitrary symmetric $\alpha$-stable process,
$0<\alpha<2$, Ryznar \cite[Theorem~1.1]{Ryznar2025ExitBall}
obtained
\[
    \EE^x\tau_{B_R}
    =\frac{(R^2-|x|^2)^{\alpha/2}}
    {\Gamma(1-\alpha/2)\Gamma(1+\alpha/2)L(1)},
    \qquad |x|<R.
\]

For the semistable process of Example~\ref{ex:stable-semistable},
$V(r)\asymp_{d,\alpha} r^{\alpha/2}$ by \eqref{eq:Pruitt}.
Moreover, since $\psi(qu)=q^\alpha\psi(u)$ for $q=e^{2\pi}$,
\eqref{eq:kappa} and \eqref{eq:Vlaplace} give
\[
    \kappa(q\lambda)=q^{\alpha/2}\kappa(\lambda),
    \qquad V(qr)=q^{\alpha/2}V(r).
\]

For the relativistic $\alpha$-stable process with mass
$m>0$, we have
\begin{equation}\label{eq:relativistic-V}
    V_m(r)=m^{-1/2}V_1(m^{1/\alpha}r)
    \asymp_\alpha r^{\alpha/2}(1+m^{1/\alpha}r)^{1-\alpha/2}.
\end{equation}
Indeed, since $\psi_m(m^{1/\alpha}u)=m[(1+u^2)^{\alpha/2}-1]$,
the identity follows from \eqref{eq:kappa} and \eqref{eq:Vlaplace}.
For $m=1$, \eqref{eq:Pruitt} in dimension one gives
$V_1(r)\asymp_\alpha r^{\alpha/2}\vee r$.

For the sum of Brownian motion and an independent standard
isotropic $\alpha$-stable process, \eqref{eq:Pruitt} applied
to a one-dimensional projection gives
\[
    V(r)\asymp (r^{-2}+r^{-\alpha})^{-1/2}
    \asymp r\wedge r^{\alpha/2},\qquad r>0,
\]
with absolute comparison constants.

For the truncated stable process of
Example~\ref{ex:truncated-stable}, polar integration in
\eqref{eq:KHL} gives
\[
    h(r)\asymp_{d,\alpha}c_0(r^{-\alpha}\wedge r^{-2}).
\]
Hence, by \eqref{eq:Pruitt},
\[
    V(r)\asymp_{d,\alpha}c_0^{-1/2}(r^{\alpha/2}\vee r).
\]

Fix $0<\alpha<2$ and take $m=c_0=1$ in the respective models.
For $0<\delta=R-|x|<1<R$, \eqref{eq:uniformexit} gives
\[
    \EE^x\tau_{B_R}\asymp_{d,\alpha}
    \begin{cases}
    \delta^{\alpha/2}R^{\alpha/2},&\text{stable or semistable},\\
    \delta^{\alpha/2}R,&\text{relativistic or truncated stable},\\
    \delta R^{\alpha/2},&\text{Brownian + stable},\\
    \delta R,&\text{Brownian motion}.
    \end{cases}
    \tag*{$\square$}
\]

\noindent\textit{Examples}~\ref{ex:geometric-stable} and
\ref{ex:stable-mixture} (continued).
Recall that $\psi_1(u)=\log(1+u^2)$ and
$\psi_2(u)=\log(1+\psi_1(u))$.
For $0<\delta=R-|x|\le R<e^{-e}$, \eqref{eq:Pruitt}
and \eqref{eq:uniformexit} give
\[
    \EE^x\tau_{B_R}\asymp_d
    \begin{cases}
    {[\log(1/\delta)\log(1/R)]^{-1/2}},&\text{for }\psi_1,\\
    {[\log\log(1/\delta)\log\log(1/R)]^{-1/2}},&\text{for }\psi_2.
    \end{cases}
\]
For the continuous mixture of Example~\ref{ex:stable-mixture},
\eqref{eq:Pruitt} in dimension one gives
\[
    V(r)\asymp\psi(1/r)^{-1/2}
    \asymp (r\wedge1)\sqrt{1+|\log r|},
    \qquad r>0.
\]
Hence, by \eqref{eq:uniformexit}, for $0<\delta=R-|x|\le1\le R$,
\[
    \EE^x\tau_{B_R}\asymp_d
    \delta\sqrt{\log(e/\delta)\log(eR)}.
    \tag*{$\square$}
\]

We now turn to bounded $C^{1,1}$ open sets.
The lower bound follows from Proposition~\ref{prop:exitball}.
Using the new barrier of Proposition~\ref{prop:barrier},
we improve the upper bound in \cite[Theorem~4.6]{MR3350043}
by obtaining a constant depending only on the dimension.
The one-dimensional result was already obtained in
\cite[Corollary~4.7]{MR3350043}.

\begin{theorem}\label{th:exit-domain}
Let $D\subset\RR^d$ be a nonempty bounded open set
that is $C^{1,1}$ at scale $r>0$. For every $x\in D$,
\begin{equation}\label{eq:exit-domain}
    c_d V(\delta_D(x))V(r)
    \le \EE^x\tau_D
    \le C_d V(\delta_D(x))
        \frac{V(\operatorname{diam}D)^2}{V(r)}.
\end{equation}
The positive constants $c_d$ and $C_d$
depend only on $d$.
\end{theorem}

For a Borel function $f:\RR^d\to\RR$, $y\in\RR^d$,
and $\rho>0$, put
\[
    \cA_\rho f(y)=
    \frac{\EE^y f(X_{\tau_{B(y,\rho)}})-f(y)}
         {\EE^y\tau_{B(y,\rho)}},
\]
whenever the numerator is finite. By \eqref{eq:uniformexit},
the denominator is finite and strictly positive.
The limit as $\rho\downarrow0$, when it exists,
defines Dynkin's \emph{characteristic operator}.

In the proof of the upper bound we use the elementary
observation that $\cA_\rho f(y)\ge0$ at any global
minimum $y$ of $f$.

\begin{proof}
Fix $x\in D$, put $\delta=\delta_D(x)$,
and let $Q$ be a nearest boundary point.
Let $B(z,r)\subset D^c$ and $B(z',r)\subset D$
be balls tangent to $\partial D$ at $Q$.

Both $B(x,\delta)$ and $B(z',r)$ are externally tangent
to $B(z,r)$ at $Q$. Hence
\[
    |x-z|=r+\delta,\qquad |x-z'|=|r-\delta|.
\]
The two interior balls are nested, so their union $B$
is a ball of radius $r\vee\delta$ with $\delta_B(x)=\delta$.
By \eqref{eq:uniformexit},
\[
    \EE^x\tau_D
    \ge\EE^x\tau_B
    \ge c_dV(\delta)V(r\vee\delta)
    \ge c_dV(\delta)V(r).
\]

For the upper bound, put $s(y)=\EE^y\tau_D$
for $y\in\RR^d$ and $R_D=\operatorname{diam}D$.
Clearly, $s=0$ on $D^c$. Since $D\subset B(y,R_D)$
for every $y\in D$, \eqref{eq:uniformexit} gives
\[
    \|s\|_\infty\le 2V(R_D)^2.
\]
By Remark~\ref{rem:atom}, $X$ has absolutely continuous
resolvent measures. Since $D$ satisfies the exterior cone
condition, \cite[Lemma~2.9]{MR3350043} implies that $s$
is continuous in $D$ and vanishes continuously at $\partial D$.

By the strong Markov property,
\[
    \cA_\rho s(y)=-1,\qquad y\in D,\quad 0<\rho\le\delta_D(y).
\]

We use the barrier
\[
    \mathfrak b_{r,z}(y)
    =1-\exp\left(-\lambda
        \frac{V(|y-z|-r)}{V(r)}\right).
\]
Here $\lambda,\varepsilon$ and $\kappa_d$ are as in
Proposition~\ref{prop:barrier}.

Choose $M=M(d)$ so that
\[
    M(1-e^{-\lambda\varepsilon})\ge2,
    \qquad M\kappa_d>1,
\]
and put
\[
    w=MV(R_D)^2\mathfrak b_{r,z}-s.
\]
Suppose that $w$ takes a negative value.
Since $w$ is continuous and nonnegative outside the bounded
set $D$, it attains its global minimum at some $y\in D$.
As $|y-z|>r$, we have
\[
    0<\mathfrak b_{r,z}(y)
    <\frac{s(y)}{MV(R_D)^2}
    \le\frac2M\le1-e^{-\lambda\varepsilon}.
\]
Thus $0<V(|y-z|-r)<\varepsilon V(r)$.
By \eqref{eq:super} and translation invariance,
\[
    0\le\limsup_{\rho\downarrow0}\cA_\rho w(y)
    \le 1-M\kappa_d\frac{V(R_D)^2}{V(r)^2}<0,
\]
since $R_D\ge2r$. This contradiction proves that $w\ge0$.

Since $|x-z|-r=\delta$, we obtain
\[
    s(x)\le MV(R_D)^2\mathfrak b_{r,z}(x)
    \le M\lambda V(R_D)^2\frac{V(\delta)}{V(r)}.
\]
This proves the upper bound.
\end{proof}

\subsection{Survival in balls, exterior domains, and annuli}

For $D$ as in Theorem~\ref{th:exit-domain}, Markov's
inequality and \eqref{eq:exit-domain} give
\begin{equation}\label{eq:survival-upper}
    \PP^x(\tau_D>t)
    \le 1\wedge\left(
        C_d\frac{V(\delta_D(x))V(\operatorname{diam}D)^2}{tV(r)}\right),
    \qquad x\in D,\quad t>0,
\end{equation}
where $C_d$ depends only on $d$.

For balls we obtain sharper estimates. At short times, the
survival probability is comparable to that in a half-space at
the same distance from the boundary. At long times, it decays
exponentially.

The upper bounds follow from the one-dimensional estimates in
Section~\ref{sec:one-dimensional} and the Markov property. We
improve the short-time lower bound of
\cite[Proposition~6.1]{MR3350043} by obtaining a constant
depending only on the dimension. We also allow a Gaussian
component. For instance, for the process of
Example~\ref{ex:truncated-stable} the lower bound in
\cite[Proposition~6.1]{MR3350043} vanishes for $R\ge2$, by
\cite[(4.5)]{MR3350043}.

\begin{proposition}\label{prop:survival-ball-lower}
Let $R>0$, $x\in B_R$ and $\delta=R-|x|$.
For $0<t\le V(R)^2$,
\begin{equation}\label{eq:survival-ball-lower}
    c_d\left(1\wedge\frac{V(\delta)}{\sqrt t}\right)
    \le \PP^x(\tau_{B_R}>t)
    \le 1\wedge\frac{CV(\delta)}{\sqrt t}.
\end{equation}

For $t\ge V(R)^2$,
\begin{equation}\label{eq:survival-ball-lower-long}
    c_d\frac{V(\delta)}{V(R)}e^{-C_dt/V(R)^2}
    \le \PP^x(\tau_{B_R}>t)
    \le C\frac{V(\delta)}{V(R)}e^{-ct/V(R)^2},
\end{equation}
where $c_d,C_d>0$ depend only on $d$, and $c,C>0$ are absolute
constants.

Both upper bounds hold for arbitrary \emph{isotropic} L\'evy
processes with unbounded characteristic exponent.
\end{proposition}

\begin{proof}
Put
\[
    T=V(R)^2,\qquad b_R(x)=\frac{V(\delta)}{V(R)}.
\]
We first prove the upper bounds without assuming unimodality.
Choose a unit vector $e$ such that $x=|x|e$ and put
\[
    Y_t=R-\langle X_t,e\rangle.
\]
Under $\PP^x$, $Y$ is a symmetric L\'evy process starting at
$\delta$ with characteristic exponent $u\mapsto\psi(|u|)$. Let
$\sigma_I$ denote its first exit time from an interval $I$.

Since $\tau_{B_R}\le\sigma_{(0,2R)}$, \eqref{eq:interval}
gives
\[
    \EE^x\tau_{B_R}
    \le\EE^x\sigma_{(0,2R)}
    \le V(\delta)V(2R)
    \le 2V(\delta)V(R).
\]
Hence, by Markov's inequality,
\begin{equation}\label{eq:survival-upper_ball}
    \PP^x(\tau_{B_R}>t)
    \le 1\wedge\frac{2V(\delta)V(R)}{t},
    \qquad t>0.
\end{equation}
The upper bound proved after
Theorem~\ref{th:halfline-survival} gives
\begin{equation}\label{eq:survival-upper_ball1}
    \PP^x(\tau_{B_R}>t)
    \le\PP^x(\sigma_{(0,\infty)}>t)
    \le 1\wedge\frac{2V(\delta)}{\sqrt t},
    \qquad t>0.
\end{equation}
By \eqref{eq:survival-upper_ball},
\[
    \PP^x(\tau_{B_R}>4T)
    \le \frac{b_R(x)}2\le\frac12.
\]
Applying Lemma~\ref{lem:survival-iteration}\textup{(i)} with
$s=a=4T$ and $\rho=1/2$, we obtain
\[
    \PP^x(\tau_{B_R}>t)
    \le b_R(x)2^{-\lfloor t/(4T)\rfloor}
    \le 2b_R(x)2^{-t/(4T)},
    \qquad t\ge4T.
\]
For $0<t\le4T$, we use \eqref{eq:survival-upper_ball1} and
$2^{-t/(4T)}\ge1/2$. Thus
\[
    \PP^x(\tau_{B_R}>t)
    \le 1\wedge\left(
        \frac{4V(\delta)}{\sqrt t\wedge V(R)}
        2^{-t/(4T)}\right),
    \qquad t>0.
\]

We now assume unimodality. Let $c_d$ be the constant in
\eqref{eq:uniformexit} and choose $M=M(d)>1$ such that
$c_dM\ge8$. For $0<t\le M^{-2}T$, choose $a\in(0,R]$ such that
$V(a)=M\sqrt t$.

Let $B'$ be the ball of radius $a$ centered at $x$ if
$\delta\ge a$ and at $(R-a)e$ otherwise. Then
$x\in B'\subseteq B_R$ and
\[
    \delta'=\delta_{B'}(x)=\delta\wedge a.
\]
By \eqref{eq:uniformexit}, \eqref{eq:survival-upper_ball1} and
the Markov property at time $t$,
\[
\begin{aligned}
    c_d M V(\delta')\sqrt t
    &\le\EE^x\tau_{B'}\\
    &\le\int_0^t\PP^x(\tau_{B'}>s)\,ds\\
    &\quad+\PP^x(\tau_{B'}>t)
        \sup_{y\in B'}\EE^y\tau_{B'}\\
    &\le 4V(\delta')\sqrt t
        +2M^2t\,\PP^x(\tau_{B'}>t).
\end{aligned}
\]
Hence
\[
    \PP^x(\tau_{B_R}>t)
    \ge\frac{c_d}{4M}
    \left(M\wedge\frac{V(\delta)}{\sqrt t}\right).
\]
Put $s=T/(2M^2)$ and $S_t(x)=\PP^x(\tau_{B_R}>t)$. The
preceding estimate and \eqref{eq:survival-upper_ball1} give
\[
    \frac{c_d}{4}b_R(x)
    \le S_{2s}(x)\le S_s(x)
    \le 2\sqrt2 M b_R(x).
\]
Thus $S_{2s}\ge q_d S_s$, where $q_d=c_d/(8\sqrt2 M)$.
By Lemma~\ref{lem:survival-iteration}\textup{(ii)},
\[
    S_t(x)\ge q_d^{t/s}S_{t\wedge s}(x),
    \qquad t>0.
\]
Applying the preceding
short-time estimate at $t\wedge s$, we obtain
\[
    S_t(x)\ge
    \frac{c_d}{4M}
    \left(1\wedge
    \frac{V(\delta)}{\sqrt t\wedge V(R)}\right)
    e^{-C_dt/T},
    \qquad t>0,
\]
where $C_d=2M^2\log(1/q_d)$. This proves both lower bounds.
\end{proof}

We now estimate the moments of the exit time from a ball,
including negative moments of order greater than $-1$.

\begin{corollary}\label{cor:moments}
Let $R>0$, $x\in B_R$ and $\delta=R-|x|$. For every $p>-1$,
\[
    \EE^x\tau_{B_R}^p\asymp_{d,p}
    \begin{cases}
        V(\delta)^{2p}, & -1<p<1/2,\\[4pt]
        V(\delta)\left(1+\log\dfrac{V(R)}{V(\delta)}\right), & p=1/2,\\[6pt]
        V(\delta)V(R)^{2p-1}, & p>1/2.
    \end{cases}
\]
\end{corollary}

\begin{proof}
Put $u=V(\delta)^2$ and $T=V(R)^2$. By
\eqref{eq:survival-lower}, \eqref{eq:Pruitt} and
\eqref{eq:survival-upper_ball1},
\[
    \left(1-2\sqrt{\frac{u}{t}}\right)_+
    \le\PP^x(\tau_{B_R}\le t)
    \le 1\wedge\frac{C_dt}{u}.
\]
For $-1<p<0$, Tonelli's theorem gives
\[
\begin{aligned}
    \frac{(4u)^p}{1-2p}
    &\le -p\int_0^\infty t^{p-1}
        \PP^x(\tau_{B_R}\le t)\,dt\\
    &=\EE^x\tau_{B_R}^p
        \le\frac{(u/C_d)^p}{1+p}.
\end{aligned}
\]
For $0<p<1/2$, integrating the survival probability gives
the same bounds on $\EE^x\tau_{B_R}^p$ in reverse order. The case $p=0$ is
immediate.

For $p\ge1/2$, splitting the integral at $u$ and $T$ and
applying Proposition~\ref{prop:survival-ball-lower}, we obtain
\[
\begin{aligned}
    \EE^x\tau_{B_R}^p
    &=p\int_0^\infty t^{p-1}
        \PP^x(\tau_{B_R}>t)\,dt\\
    &\asymp_{d,p}
        u^p+\sqrt u\int_u^T t^{p-3/2}\,dt
        +\sqrt u\,T^{p-1/2}.
\end{aligned}
\]
Since $u\le T$, the first term is bounded by the last. For
$p=1/2$, the middle term equals
\[
    \sqrt u\log(T/u)
    =2V(\delta)\log\frac{V(R)}{V(\delta)}.
\]
For $p>1/2$, it is bounded by $\sqrt u\,T^{p-1/2}/(p-1/2)$.
\end{proof}

For the isotropic $\alpha$-stable process, $0<\alpha\le2$,
Getoor \cite[p.~75, (B)]{MR137148} obtained an explicit formula
for the second moment of the exit time from a ball.

\begin{renewalremark}
For $-1<p<1/2$, the first estimate extends to every convex
open set $D\subsetneq\RR^d$, with $\delta=\delta_D(x)$.

Indeed, let $H$ be a supporting half-space containing $D$ with
$\delta_H(x)=\delta$. By \eqref{eq:survival-lower},
\eqref{eq:Pruitt} and the half-space estimate following
Theorem~\ref{th:halfline-survival},
\[
    \PP^x(\tau_D\le t)\le C_d\frac{t}{V(\delta)^2},
    \qquad
    \PP^x(\tau_D>t)\le\frac{2V(\delta)}{\sqrt t}.
\]
The assertion follows by integration. For a half-space $H$,
the same half-space estimate gives $\EE^x\tau_H^p=\infty$ for
every $x\in H$ and $p\ge1/2$.\hfill$\square$
\end{renewalremark}

We turn to survival in the complement of a closed ball.
\mbox{For $R>0$, let}
\[
    T_R=\inf\{t\ge0:|X_t|\le R\}
    =\tau_{\overline{B_R}^{\,c}}
\]
be the \emph{first hitting time} of $\overline{B_R}$.

For pure-jump processes, the following upper bound is known in
dimension one \cite[Remark~6]{MR3350043} and, under global
WLSC and WUSC with indices $0<\alpha\le\beta<2$, in all dimensions
\cite[Theorem~6.3(i)]{MR3350043}. We dispense with the scaling
assumptions and allow a Gaussian component. The constant
depends only on $d$.

\begin{proposition}\label{prop:exterior-survival-upper}
There is a constant $C_d>0$, depending only on $d$,
such that for all $R,t>0$ and $|x|\ge R$,
\begin{equation}\label{eq:exterior-survival-upper}
    \PP^x(T_R>t)
    \le C_d\left(1\wedge
        \frac{V(|x|-R)}{\sqrt t\wedge V(R)}\right).
\end{equation}
\end{proposition}

\begin{proof}
Put $\delta=|x|-R$ and choose $a\in(0,R]$ such that
\[
    V(a)=\sqrt t\wedge V(R).
\]
The assertion is immediate if $\delta=0$ or $\delta\ge a$.

Suppose that $0<\delta<a$. Put $z=(R-a)x/|x|$ and consider the
annulus
\[
    A=B(z,4a)\setminus\overline{B(z,a)}.
\]
Since $|x-z|=a+\delta<2a$, we have $x\in A$ and
$\delta_A(x)=\delta$. The set $A$ is $C^{1,1}$ at scale $a$.
By Theorem~\ref{th:exit-domain} and subadditivity of $V$,
\[
    \EE^x\tau_A
    \le C_d\frac{V(8a)^2}{V(a)}V(\delta)
    \le C'_d V(\delta)V(a).
\]
Since $\overline{B(z,a)}\subseteq\overline{B_R}$, Markov's
inequality and \cite[(2.25)]{MR3350043} give
\[
\begin{aligned}
    \PP^x(T_R>t)
    &\le\PP^x(\tau_A>t)
        +\PP^x(|X_{\tau_A}-z|\ge4a)\\
    &\le\EE^x\tau_A
        \left(\frac1t+\frac{C_d}{V(4a)^2}\right)\\
    &\le C'_d\frac{V(\delta)}{V(a)},
\end{aligned}
\]
because $V(a)^2\le t$.
\end{proof}

For $0<t\le V(R)^2$, comparison with a tangent half-space
gives a matching lower bound in every dimension. For
$t\ge V(R)^2$, the right-hand side of
\eqref{eq:exterior-survival-upper} is independent of $t$. Thus
a matching lower bound for all such $t$ is equivalent to the
corresponding lower bound for $\PP^x(T_R=\infty)$.

In dimensions one and two, $X$ may be recurrent, in which case
this probability is zero. Global weak upper scaling of $\psi$
with index $\beta<d$ ensures transience. For an upper bound on
$\PP^x(T_R<\infty)$, see \cite[Proposition~5.8]{MR3350043}.

Under global WLSC and WUSC with indices
$0<\alpha\le\beta<\min(2,d)$, a two-sided estimate for
$\PP^x(T_R>t)$ was obtained in \cite[Theorem~6.3(ii)]{MR3350043}.
For $d\ge3$, we obtain it without any scaling assumptions.

\begin{theorem}\label{cor:exterior-survival}\label{th:main}
Let $d\ge3$. Then
\begin{equation}\label{eq:exterior-survival}
    \PP^x(T_R>t)\asymp_d
    1\wedge\frac{V(|x|-R)}{\sqrt t\wedge V(R)},
    \qquad 0<R\le |x|,\quad t>0.
\end{equation}
\nopagebreak
In particular,
\begin{equation}\label{eq:avoid}
    \PP^x(T_R=\infty)\asymp_d
    1\wedge\frac{V(|x|-R)}{V(R)},
    \qquad 0<R\le |x|.
\end{equation}

For $0<t\le V(R)^2$, \eqref{eq:exterior-survival} holds in
every dimension.

Both lower bounds hold with an absolute constant for arbitrary
\emph{isotropic} L\'evy processes with unbounded
characteristic exponent.
\end{theorem}

\begin{proof}
The upper bounds follow from
Proposition~\ref{prop:exterior-survival-upper}, by letting
$t\to\infty$ for \eqref{eq:avoid}.

For the lower bounds we assume only that $X$ is isotropic and
has unbounded characteristic exponent.

Let $|x|>R$. The half-space
\[
    H=\{y\in\RR^d:\langle y,x\rangle>R|x|\}
\]
is contained in $\overline{B_R}^{\,c}$ and
$\delta_H(x)=|x|-R$. By the half-space estimate following
Theorem~\ref{th:halfline-survival},
\[
    \PP^x(T_R>t)\ge\PP^x(\tau_H>t)
    \ge c\left(1\wedge\frac{V(|x|-R)}{\sqrt t}\right).
\]
This proves the lower bound in \eqref{eq:exterior-survival}
for $0<t\le V(R)^2$ in every dimension.

For $d\ge3$, Proposition~\ref{prop:lower} gives the lower
bound in \eqref{eq:avoid}. Since
$\PP^x(T_R>\nobreak t)\ge\PP^x(T_R=\infty)$, this also proves the lower
bound in \eqref{eq:exterior-survival} for $t>V(R)^2$. Both
constants are absolute.
\end{proof}

\noindent\textit{Examples}~\ref{ex:truncated-stable},
\ref{ex:relativistic} and~\ref{ex:stable-semistable}
(continued). Let $d\ge3$, $0<\alpha<2$ and take $m=c_0=1$ in
the respective models. For $0<\delta=|x|-R<1<R$,
\eqref{eq:avoid}~gives
\[
    \PP^x(T_R=\infty)\asymp_{d,\alpha}
    \begin{cases}
        \delta^{\alpha/2}/R^{\alpha/2},&\text{stable or semistable},\\
        \delta^{\alpha/2}/R,&\text{relativistic or truncated stable},\\
        \delta/R^{\alpha/2},&\text{Brownian + stable},\\
        \delta/R,&\text{Brownian motion}.
    \end{cases}
\]
By \eqref{eq:exterior-survival}, replacing each quotient $a/b$
by
\[
    1\wedge\frac{a}{\sqrt t\wedge b}
\]
gives the corresponding estimates for $\PP^x(T_R>t)$,
$t>0$.\hfill$\square$

For explicit first-hit distributions of symmetric stable
processes, see \cite{MR126885}.

Let $0<r<R$ and $A=B_R\setminus\overline{B_r}$. Put $w=R-r$
and $T=V(w)^2$.
Since $\tau_A=\tau_{B_R}\wedge T_r$, we have
\[
    \PP^x(\tau_A>t)
    \le \PP^x(\tau_{B_R}>t)
    \wedge\PP^x(T_r>t).
\]
For $d\ge3$ and $0<t\le T$, we prove the reverse inequality
up to a constant depending only on $d$, without assuming
weak scaling.

For $x\in A$, write
\[
    \delta_i=|x|-r,\qquad \delta_o=R-|x|,
\]
and define
\[
    F_A(t,x)=1\wedge
    \frac{V(\delta_o)}{\sqrt t}
    \wedge\frac{V(\delta_i)}{\sqrt t\wedge V(r)},
    \qquad t>0.
\]
Put $b_A(x)=F_A(T,x)$.

\begin{theorem}\label{th:annular-survival}
Let $x\in A$. If $d\ge3$ or $w\le r$, then
\begin{equation}\label{eq:annular-survival}
    c_d F_A(t,x)\le\PP^x(\tau_A>t)
    \le C_d F_A(t,x),\qquad 0<t\le T,
\end{equation}
and
\begin{equation}\label{eq:annular-survival-long}
    c_d b_A(x)e^{-C_dt/T}
    \le\PP^x(\tau_A>t)
    \le C_d b_A(x)e^{-ct/T},
    \qquad t\ge T.
\end{equation}
Both upper bounds hold in every dimension for all $0<r<R$.
The first upper bound holds for every $t>0$.

The positive constants $c_d,C_d$ depend only on $d$, and
$c>0$ is absolute.
\end{theorem}

\begin{proof}
Put $S_t(x)=\PP^x(\tau_A>t)$. By
\eqref{eq:survival-upper_ball1},
\[
    S_t(x)\le\PP^x(\tau_{B_R}>t)
    \le 1\wedge\frac{2V(\delta_o)}{\sqrt t},
    \qquad t>0.
\]
Combining this with $S_t(x)\le\PP^x(T_r>t)$ and
Proposition~\ref{prop:exterior-survival-upper} gives
\[
    S_t(x)\le C_d F_A(t,x),\qquad t>0.
\]
Since $\delta_o\le w$, \eqref{eq:survival-upper_ball1} also
gives
\[
    \sup_{x\in A}S_{16T}(x)\le\frac12.
\]
Applying Lemma~\ref{lem:survival-iteration}\textup{(i)}
with $s=T$, $a=16T$ and $\rho=1/2$, we obtain
\[
    S_t(x)\le 2^{-\lfloor(t-T)/(16T)\rfloor}S_T(x)
    \le C_d b_A(x)2^{-t/(16T)},
    \qquad t\ge T.
\]
Thus we may take $c=(\log 2)/16$.

We turn to the lower bounds. For every $x\in A$, the ball
\[
    B_x=B\left(\frac{R+r}{2}\frac{x}{|x|},\frac w2\right)
\]
is contained in $A$ and
$\delta_{B_x}(x)=\delta_A(x)=\delta_i\wedge\delta_o$.
Since $V(w)\le2V(w/2)$,
Proposition~\ref{prop:survival-ball-lower} gives, in every
dimension,
\[
    S_t(x)\ge\PP^x(\tau_{B_x}>t)
    \ge c_d\left(1\wedge\frac{V(\delta_A(x))}{\sqrt t}\right),
    \qquad 0<t\le T/4.
\]
If $\delta_o\le\delta_i$, the expression in parentheses
equals $F_A(t,x)$.

Now assume that $d\ge3$ and $\delta_i<\delta_o$. For
$0<t\le T/4$, we have $\sqrt t\le V(w/2)\le V(\delta_o)$,
so
\[
    F_A(t,x)=1\wedge
    \frac{V(\delta_i)}{\sqrt t\wedge V(r)}.
\]

Put $\sigma=\tau_A\wedge t$. Since
$F_A(s,x)\le\sqrt{t/s}\,F_A(t,x)$ for $0<s\le t$, the upper
bound gives
\[
    \EE^x\sigma=\int_0^t S_s(x)\,ds
    \le C_d t F_A(t,x).
\]
On the event $\{\tau_A\le t<T_r\}$, we have
$|X_\sigma-x|\ge\delta_o>w/2$.
By the proof of \cite[Lemma~2.1]{MR3350043}, applied to the
stopping time $\sigma$ (see also
\cite[Remark~1]{MR3350043}), and by \eqref{eq:Pruitt},
\[
\begin{aligned}
    \PP^x(\tau_A\le t<T_r)
    &\le\PP^x(|X_\sigma-x|\ge w/2)\\
    &\le C_d h(w/2)\EE^x\sigma\\
    &\le C'_d\frac{t}{T}F_A(t,x).
\end{aligned}
\]
Hence, by \eqref{eq:exterior-survival},
\[
\begin{aligned}
    S_t(x)
    &=\PP^x(T_r>t)-\PP^x(\tau_A\le t<T_r)\\
    &\ge\left(c-C'_d\frac{t}{T}\right)F_A(t,x).
\end{aligned}
\]
Taking $\varepsilon=1/4\wedge c/(2C'_d)$, we obtain
\[
    S_t(x)\ge c_d F_A(t,x),
    \qquad x\in A,\quad 0<t\le\varepsilon T.
\]

Put $s=\varepsilon T/2$. Since
\[
    F_A(2s,x)\ge 2^{-1/2}F_A(s,x),
\]
these estimates give $S_{2s}\ge q_d S_s$ for some
$q_d\in(0,1)$.
By Lemma~\ref{lem:survival-iteration}\textup{(ii)},
\[
    S_t(x)\ge q_d^{t/s}S_{t\wedge s}(x),
    \qquad t>0.
\]
Since $F_A(t,x)$ is
nonincreasing in $t$, we obtain
\[
    S_t(x)\ge c_d F_A(t\wedge T,x)e^{-C_dt/T},
    \qquad t>0,
\]
where $C_d=2\log(1/q_d)/\varepsilon$. This proves both
lower bounds.

Finally, if $w\le r$, then $T\le V(r)^2$ and
\[
    F_A(t,x)=1\wedge\frac{V(\delta_A(x))}{\sqrt t},
    \qquad 0<t\le T.
\]
Thus the estimate for $B_x$ above gives the required lower
bound for $0<t\le T/4$ in every dimension. The same
argument with $\varepsilon=1/4$ completes the proof.
\end{proof}

When $t\le V(r)^2$, we have
\[
    F_A(t,x)=1\wedge
        \frac{V(\delta_A(x))}{\sqrt t}.
\]
For $t>V(r)^2$, the inner boundary factor
in $F_A(t,x)$ no longer depends on~$t$.

Suppose that $d\ge3$ and $w>r$. If $\delta_i\le\delta_o$, then
$V(w)\le 2V(\delta_o)$, so \eqref{eq:avoid} and
\eqref{eq:annular-survival} give
\[
    \PP^x(\tau_A>t)\asymp_d\PP^x(T_r=\infty),
    \qquad V(r)^2\le t\le V(w)^2.
\]

As for balls, the survival estimates give
estimates for moments of the exit time.

\begin{corollary}\label{cor:annular-moments}
Let $x\in A$, $p>0$, and let $B_x$ be the ball defined in
the proof of Theorem~\ref{th:annular-survival}. If $d\ge3$
or $w\le r$, then
\[
    \EE^x\tau_A^p\asymp_{d,p}
    \EE^x\tau_{B_x}^p+T^p b_A(x).
\]
For $w\le r$, the second term may be omitted. For $p>1/2$,
the first term may be omitted.

The upper bound holds for every annulus in every dimension.
\end{corollary}

\begin{proof}
Put $\delta=\delta_A(x)=\delta_{B_x}(x)$. Since
$T\le4V(w/2)^2$, Proposition~\ref{prop:survival-ball-lower}
gives
\[
    \PP^x(\tau_{B_x}>t)\asymp_d
    1\wedge\frac{V(\delta)}{\sqrt t},
    \qquad 0<t\le T.
\]
For such $t$, $F_A(t,x)$ equals the right-hand side if
$\delta_o\le\delta_i$ or $t\le V(r)^2$. Otherwise,
$V(\delta_o)\ge\sqrt T/2$, so $F_A(t,x)\le2b_A(x)$.

Thus, by Theorem~\ref{th:annular-survival}, in every
dimension,
\[
    \PP^x(\tau_A>t)
    \le C_d\left(
    \PP^x(\tau_{B_x}>t)
    +b_A(x)e^{-ct/T}\right),
    \qquad t>0.
\]
Integration against $pt^{p-1}\,dt$ gives the upper bound.

If $d\ge3$ or $w\le r$, then $B_x\subset A$ and
Theorem~\ref{th:annular-survival} give
\[
\begin{aligned}
    \EE^x\tau_A^p
    &\ge \EE^x\tau_{B_x}^p
    \vee\big(T^p\PP^x(\tau_A>T)\big)\\
    &\ge c_d\big(\EE^x\tau_{B_x}^p+T^p b_A(x)\big).
\end{aligned}
\]
Finally, by Corollary~\ref{cor:moments},
\[
    \EE^x\tau_{B_x}^p
    \ge c_{d,p}T^{p-1/2}V(\delta),
\]
with comparability for $p>1/2$. Since
$V(\delta)\le\sqrt T\,b_A(x)$, with equality for $w\le r$,
the two simplifications follow.
\end{proof}

In particular, if $d\ge3$ or $w\le r$, then
$\EE^x\tau_A^p\asymp_{d,p}T^{p-1}\EE^x\tau_A$ for every
$p>1/2$.

For recurrent processes, the lower bounds in
Theorem~\ref{th:annular-survival} and
Corollary~\ref{cor:annular-moments} cannot hold uniformly
in $R$.

Indeed, fix $0<r<|x|$ and let $R\to\infty$. Since
$0\le V(w)-V(\delta_o)\le V(\delta_i)$, we have
\[
    b_A(x)\longrightarrow
    1\wedge\frac{V(\delta_i)}{V(r)}>0.
\]
On the other hand, by recurrence,
\[
    \frac{\tau_A}{T}\le\frac{T_r}{T}
    \longrightarrow0\qquad\text{almost surely}.
\]
The exponential upper bound in
Theorem~\ref{th:annular-survival} ensures uniform
integrability of $(\tau_A/T)^p$ for every $p>0$. Thus
\[
    \PP^x(\tau_A>T)\to0,
    \qquad
    \frac{\EE^x\tau_A^p}{T^p}\to0.
\]
In dimensions one and two, Brownian motion and the
truncated stable process of
Example~\ref{ex:truncated-stable} are recurrent by the
Chung--Fuchs criterion \cite{MR1739520}.

\subsection{Survival in \texorpdfstring{$C^{1,1}$}{C1,1} sets}

We now dispense with the global weak scaling assumptions in
\cite[Remark~7, (6.3)]{MR3350043} and obtain comparison
constants depending only on the dimension.

\begin{theorem}\label{th:survival-C11-short}
Let $D\subsetneq\RR^d$ be a nonempty open set that is
$C^{1,1}$ at scale $r>0$. Then
\begin{equation}\label{eq:survival-C11-short}
    \PP^x(\tau_D>t)\asymp_d
    1\wedge\frac{V(\delta_D(x))}{\sqrt t},
    \qquad x\in D,\quad 0<t\le V(r)^2.
\end{equation}
\end{theorem}

\begin{proof}
Fix $x\in D$ and put $\delta=\delta_D(x)$. As in the proof
of Theorem~\ref{th:exit-domain}, there are balls $B$ and $B'$
of radii $r\vee\delta$ and $r$, respectively, such that
\[
    B\subseteq D\subseteq E=(\overline{B'})^c,
    \qquad \delta_B(x)=\delta_E(x)=\delta.
\]
Since $t\le V(r)^2\le V(r\vee\delta)^2$, the assertion follows
from $\tau_B\le\tau_D\le\tau_E$ and
Propositions~\ref{prop:survival-ball-lower}
and~\ref{prop:exterior-survival-upper}.
\end{proof}

Let $D$ be a bounded open set that is $C^{1,1}$ at scale
$r>0$, and let $\lambda_1(D)$ denote the principal eigenvalue
of the negative generator of $X$ killed on leaving $D$.

If $\psi$ satisfies global WLSC and WUSC with indices
$0<\alpha\le\beta<2$, then
\cite[Theorem~4.5, (4.4)]{MR3249349} gives
\[
    \PP^x(\tau_D>t)\asymp
    e^{-\lambda_1(D)t}
    \left(1\wedge
        \frac{V(\delta_D(x))}{\sqrt t\wedge V(r)}\right),
    \qquad x\in D,\quad t>0,
\]
with comparison constants depending only on $d$,
the scaling parameters of $\psi$, and $\operatorname{diam}D/r$.

Without any scaling assumptions, for every bounded open set
$D$ containing a ball of radius $r$,
\[
    \frac{1}{2V(\operatorname{diam}D)^2}
    \le\lambda_1(D)\le\frac{C_d}{V(r)^2}.
\]
Indeed, for $B=B_R$, the $L^2$-norm of the Green operator
satisfies
\[
    \frac1{|B|}\int_B\EE^x\tau_B\,dx
    \le\frac1{\lambda_1(B)}
    \le\sup_{x\in B}\EE^x\tau_B.
\]
By \eqref{eq:uniformexit} and subadditivity of $V$,
\[
    \frac1{2V(R)^2}\le\lambda_1(B_R)
    \le\frac{C_d}{V(R)^2}.
\]
The assertion follows by domain monotonicity.
Cf.~\cite[Proposition~4.4]{MR3249349}.

\section*{Acknowledgments}
We thank Ren\'e L. Schilling for his support, particularly during
Tomasz Grzywny's postdoctoral stay. His work on Fourier methods in the
analysis of Markov processes has been a source of inspiration for our research.

We used ChatGPT as an aid in preparing and reviewing
the manuscript, but we take full responsibility for its content.

\appendix
\section{Auxiliary results and proofs}
\subsection{A renewal lemma}

The following lemma is used in the proof of Proposition~\ref{prop:Vlogconc}.
It also follows from the theory of scale functions
\cite[Theorems~4.1 and~1.2]{MR3014147}.
Our direct proof, inspired by the discrete argument in
\cite[Lemma~3]{MR4236495}, uses the renewal equation.
\begin{lemma}\label{lem:sub-log}
Let $S$ be a possibly killed subordinator with Laplace exponent
\[
 \kappa(\theta)=q+b\theta+
 \int_0^\infty(1-e^{-\theta s})\pi(s)\,ds,
\]
where $q\ge0$ is the killing rate, $b\ge0$ is the drift,
and the L\'evy density $\pi$ is nonincreasing.
Assume that $\kappa\not\equiv0$. Put $S_t=\infty$ after killing.
Then the renewal function
\[
 U(x)=\int_0^\infty\PP(S_t\le x)\,dt
\]
is log-concave on $(0,\infty)$.
\end{lemma}
\begin{proof}
Set $U(x)=0$ for $x<0$ and let $\cU$ be the renewal measure of $S$.
By Tonelli's theorem,
\[
 \int_{[0,\infty)} e^{-\theta s}\cU(ds)
 =\theta\int_0^\infty e^{-\theta x}U(x)\,dx
 =1/\kappa(\theta),\qquad \theta>0 .
\]
Thus $U$ is finite and right-continuous. Also, $U(x)>0$ for $x>0$ by
right continuity of $S$ at zero. It suffices to show that $U(x)/U(x+r)$
is nondecreasing in $x>0$ for each $r>0$. Indeed, this implies
\[
 U(x+r)^2\ge U(x)U(x+2r),\qquad x,r>0.
\]
Thus $\log U$ is midpoint concave and hence concave by right continuity.

First let $b=0$ and $\Lambda=\int_0^\infty\pi(s)\,ds<\infty$.
Conditioning on the first jump or killing gives
\[
 (q+\Lambda)U(x)=1+\int_0^x U(s)\pi(x-s)\,ds,\qquad x\ge0.
\]
Fix $r,c>0$ and put $F(x)=cU(x+r)-U(x)$ for $x\in\RR$.
We show that $F(x)\le0$ implies $F(y)\le0$ whenever $0\le x\le y$.
This proves the claim since for $x>0$,
$F(x)\le0$ means $U(x)/U(x+r)\ge c$. By the renewal equation,
\[
 (q+\Lambda)F(x)=c-1+\int_{-r}^x F(s)\pi(x-s)\,ds,\qquad x\ge0 .
\]
If $F$ takes a nonpositive value on $[0,\infty)$, let $x_0$ be the first
such point. It exists by right continuity. We have $F(s)\ge0$ for
$-r\le s<x_0$, since $U(s)=0$ for $s<0$ and $x_0$ is the first
such point. As $x$ increases from $x_0$, the integral over
$[-r,x_0]$ can only decrease since $\pi$ is nonincreasing. Subtracting the equation at $x_0$
and using $F(x_0)\le0$ gives
\[
 (q+\Lambda)F^+(x)\le\int_{x_0}^x F^+(s)\pi(x-s)\,ds,\qquad x>x_0 .
\]
Multiply by $e^{-x}$ and integrate over $(x_0,\infty)$. By Tonelli's theorem,
\[
 (q+\Lambda)M\le M\int_0^\infty e^{-s}\pi(s)\,ds,\qquad
 M=\int_{x_0}^\infty e^{-x}F^+(x)\,dx<\infty .
\]
Thus $\kappa(1)M\le0$, so $M=0$. Right continuity gives $F\le0$ on $[x_0,\infty)$.

In general, keep the killing rate $q$ and take driftless subordinators
with nonincreasing integrable L\'evy densities
\[
 \pi_n(s)=\min\{\pi(s),n\}+2bn^2\1_{(0,1/n)}(s).
\]
Their Laplace exponents converge to $\kappa$ by monotone convergence and
$2n^2\int_0^{1/n}(1-e^{-\theta s})\,ds\to\theta$.
By the continuity theorem for Laplace transforms, the tilted renewal measures
$e^{-s}\cU_n(ds)$ converge weakly to $e^{-s}\cU(ds)$. Consequently $U_n(x)\to U(x)$
at every continuity point of $U$. For fixed $r>0$, passing to the limit in
$U_n(x+r)^2\ge U_n(x)U_n(x+2r)$ gives the same inequality for $U$ except at
countably many $x>0$. Right continuity extends it to every $x>0$.
\end{proof}

\begin{renewalremark}\hypertarget{rem:not-concave}{}
Log-concavity of $V$ is weaker than concavity of $V$ itself.
For instance, if the L\'evy measure of an isotropic unimodal process
with unbounded exponent is nonzero and has compact support, then
$V'$ fails to be nonincreasing, see \cite[Remark~8]{MR3350043}.

Without unimodality even log-concavity may fail. Consider the
one-dimensional symmetric compound Poisson process with L\'evy
density $\nu(x)=\frac12|x|e^{-|x|}$. Then
\[
 \psi(\xi)=\int_0^\infty(1-\cos(\xi x))xe^{-x}\,dx
 =\frac{\xi^2(3+\xi^2)}{(1+\xi^2)^2}.
\]
By the Wiener--Hopf factorization \eqref{eq:kappa},
\[
 \kappa(\lambda)=\frac{\lambda(\lambda+\sqrt3)}{(\lambda+1)^2}.
\]
By \eqref{eq:Vlaplace},
\[
 \int_0^\infty e^{-\lambda x}V(x)\,dx
 =\frac{(\lambda+1)^2}{\lambda^2(\lambda+\sqrt3)}.
\]
Inverting the Laplace transform we obtain
\[
 V(x)=1+\frac{x}{\sqrt3}
 -\frac{(\sqrt3-1)^2}{3}(1-e^{-\sqrt3 x}),\qquad x\ge0.
\]
Hence $(\log V)''(0+)=(\sqrt3-1)^2-(2-\sqrt3)^2
=2\sqrt3-3>0$, so $\log V$ is strictly convex near zero.

The same example can be modified to have both an infinite L\'evy
measure and a nonzero Gaussian component. Indeed, let
\[
 \psi_\varepsilon(\xi)=\psi(\xi)+\varepsilon(|\xi|+\xi^2),
 \qquad \varepsilon\ge0.
\]
The corresponding L\'evy density is
$\nu_\varepsilon(x)=\frac12|x|e^{-|x|}+\varepsilon/(\pi |x|^2)$.
For $\varepsilon\ge0$ let $\kappa_\varepsilon$ and $V_\varepsilon$
correspond to $\psi_\varepsilon$, with the normalization
in \eqref{eq:kappa}. Thus $V_0=V$.
Since $\log\psi\le\log\psi_\varepsilon\le\log\psi_1$ for
$0<\varepsilon\le1$, dominated convergence in \eqref{eq:kappa} gives
$\kappa_\varepsilon(\lambda)\to\kappa_0(\lambda)$ for every $\lambda>0$
as $\varepsilon\downarrow0$. As in the proof of Lemma~\ref{lem:sub-log},
\eqref{eq:Vlaplace} then gives $V_\varepsilon(x)\to V_0(x)$ for every
$x>0$, since $V_0$ is continuous there. By strict convexity of
$\log V_0$ near zero we may choose
$0<x<y$ such that
\[
 V_0\left(\frac{x+y}{2}\right)^2<V_0(x)V_0(y).
\]
The same inequality holds for $V_\varepsilon$ for all sufficiently
small $\varepsilon>0$, so $V_\varepsilon$ is not log-concave.\hfill$\square$
\end{renewalremark}

\subsection{The exterior of a ball}

We give a direct proof of the lower bound in \eqref{eq:avoid}.

\begin{lemma}\label{lem:newton}
For every isotropic L\'evy process in dimension $d\ge3$,
\begin{equation}\label{eq:newton}
 \PP^x(T_R=\infty)\ge1-\left(\frac R{|x|}\right)^{d-2},
 \qquad |x|>R.
\end{equation}
\end{lemma}
\begin{proof}
The bounded function
\[
 f_R(y)=1\wedge\left(\frac R{|y|}\right)^{d-2}
\]
is superharmonic for the ordinary Laplacian in $\RR^d$ (in the
distributional sense, its Laplacian is a nonpositive surface measure
on $\partial B_R$). Consequently the mean of $f_R$ over every
sphere centered at $y$ is at most $f_R(y)$. Since each increment
$X_t-X_0$ has a rotationally invariant distribution (a mixture
of uniform measures on spheres),
$\EE^y f_R(X_t)\le f_R(y)$ for every $t>0$.
Thus $f_R(X_t)$ is a bounded supermartingale. Apply optional stopping
at $T_R\wedge n$, use $f_R=1$ on $\overline{B_R}$, and send
$n\to\infty$. This yields
$\PP^x(T_R<\infty)\le f_R(x)$, which is \eqref{eq:newton}.
\end{proof}

\begin{proposition}\label{prop:lower}
Let $X$ be an \emph{isotropic} L\'evy process in $\RR^d$ with
$d\ge3$ and unbounded characteristic exponent.
There is an absolute constant $c>0$ such that, for all
$R>0$ and $|x|>R$,
\begin{equation}\label{eq:lower}
 \PP^x(T_R=\infty)\ge c\left(1\wedge\frac{V(|x|-R)}{V(R)}\right).
\end{equation}
\end{proposition}
\begin{proof}
First assume that $R<|x|<2R$ and put $e=x/|x|$. Consider the strip
$S=\{y\in\RR^d:R<\langle y,e\rangle<2R\}$ and the half-space
$H=\{y\in\RR^d:\langle y,e\rangle>R\}$. On the event
$A=\{\tau_S<\tau_H\}$ we have $\tau_S<T_R$ and $|X_{\tau_S}|\ge2R$.
Writing $c_{\mathrm{exit}}$ for the absolute constant in
\eqref{eq:1Dexit}, we obtain
$\PP^x(A)\ge c_{\mathrm{exit}}V(|x|-R)/V(R)$.
The strong Markov property and \eqref{eq:newton} give
\begin{align*}
 \PP^x(T_R=\infty)
 &\ge\EE^x[\1_A\PP^{X_{\tau_S}}(T_R=\infty)]\\
 &\ge(1-2^{2-d})\PP^x(A)
 \ge c_{\mathrm{exit}}(1-2^{2-d})\frac{V(|x|-R)}{V(R)}.
\end{align*}
If $|x|\ge2R$, then \eqref{eq:newton} directly implies
$\PP^x(T_R=\infty)\ge1-2^{2-d}$. Since $1-2^{2-d}\ge1/2$,
we may take $c=\frac12\min(1,c_{\mathrm{exit}})$ in \eqref{eq:lower}.
\end{proof}

We return to the unimodal case. In constructing the barrier, we use
the following lemma to bound from below the contribution of the
Taylor remainder $e^{-u}-1+u$.

For $R>0$, let
\begin{equation}\label{eq:g}
 g_R(x)=V(|x|-R),\qquad x\in\RR^d.
\end{equation}
We are interested in points $x$ outside the ball and close to its
boundary. For $|x|>R$, put $\delta=|x|-R$ and define
\begin{equation}\label{eq:Q}
 Q_R(x)=a|\nabla g_R(x)|^2+
 \int_{\RR^d}\big(g_R(x)-g_R(x+z)\big)_+^2\,\nu(dz).
\end{equation}
The Gaussian term is omitted if $a=0$. If $a>0$, then $g_R$ is
differentiable at $x$ by \cite[Lemma~2.2]{MR3350043}.

\begin{lemma}\label{lem:energy}
There exist $\varepsilon_0=\varepsilon_0(d)\in(0,1)$ and
$c_0=c_0(d)>0$ such that, for every $R>0$ and $|x|>R$,
\begin{equation}\label{eq:energy}
 \frac{V(\delta)}{V(R)}\le\varepsilon_0
 \quad\Longrightarrow\quad Q_R(x)\ge c_0.
\end{equation}
\end{lemma}

\begin{proof}
By \eqref{eq:Pruitt},
\[
 c_*\le V(r)^2h(r)\le C_*,\qquad r>0,
\]
with constants depending only on $d$. Choose $0<\varepsilon_0<1/4$
so small that
\[
 C_*\varepsilon_0^2\le c_*/8.
\]
Suppose that $V(\delta)\le\varepsilon_0 V(R)$. In particular,
$\delta<R/4$ by subadditivity of $V$.

Since $2V(\delta)<V(R)$, by continuity we may choose $s\in(\delta,R)$
such that
\[
 V(s)=2V(\delta).
\]
By log-concavity of $V$, for $0<u<\delta$,
\[
 \frac{\log V(\delta)-\log V(\delta-u)}{u}
 \ge \frac{\log V(s)-\log V(\delta)}{s-\delta}
 =\frac{\log 2}{s-\delta}.
\]
It follows that
\[
 \frac{V(\delta-u)}{V(\delta)}
 \le 2^{-u/s}\le 1-\frac{u}{2s}.
\]
Since $V$ vanishes on $(-\infty,0]$, we obtain
\begin{equation*}\tag{*}\label{eq:V-drop}
 V(\delta)-V(\delta-u)
 \ge\frac{V(\delta)}2\left(1\wedge\frac us\right),
 \qquad u\ge0.
\end{equation*}
In particular, if $a>0$, then
\[
 |\nabla g_R(x)|=V'(\delta)\ge\frac{V(\delta)}{2s}.
\]

We now consider jumps towards the ball. Put $e=x/|x|$ and
\[
 \mathcal C=\{z\in\RR^d:\langle z,e\rangle\le-3|z|/4\}.
\]
For $z\in\mathcal C$ with $|z|\le R$,
\begin{align*}
 |x+z|^2
 &\le |x|^2-\tfrac32|x||z|+|z|^2\\
 &\le |x|^2-\tfrac12|x||z|
 \le (|x|-|z|/4)^2.
\end{align*}
Thus, by monotonicity of $V$ and \eqref{eq:V-drop},
\begin{align*}
 g_R(x)-g_R(x+z)
 &\ge V(\delta)-V(\delta-|z|/4)\\
 &\ge\frac{V(\delta)}8\left(1\wedge\frac{|z|}{s}\right).
\end{align*}

Let $\omega_-(d)>0$ be the fraction of the surface area of the
unit sphere occupied by $\mathcal C$. By isotropy,
\begin{align*}
 Q_R(x)
 &\ge\frac{\omega_-(d)}{64}V(\delta)^2
 \left[\frac{a}{s^2}
 +\int_{|z|\le R}\left(1\wedge\frac{|z|^2}{s^2}\right)\nu(dz)
 \right]\\
 &=\frac{\omega_-(d)}{64}V(\delta)^2\big(h(s)-L(R)\big).
\end{align*}
Finally, since $V(s)=2V(\delta)$ and $L(R)\le h(R)$,
\begin{align*}
 V(\delta)^2\big(h(s)-L(R)\big)
 &\ge\frac{c_*}{4}-C_*\varepsilon_0^2\\
 &\ge\frac{c_*}{8}.
\end{align*}
This proves the assertion.
\end{proof}

\begin{remark}
The Gaussian term in \eqref{eq:Q} is necessary. For Brownian motion
with $\psi(\xi)=a|\xi|^2$, $a>0$, we have $\nu=0$ and $V(s)=s/\sqrt a$
for $s\ge0$. Thus for $|x|>R$,
\[
 Q_R(x)=a|\nabla g_R(x)|^2=1.
   \tag*{$\square$}
\]
\end{remark}

We use the operators $\cA_\rho$ defined before the proof
of Theorem~\ref{th:exit-domain} and write
$\tau_\rho=\tau_{B(x,\rho)}$ for fixed $x$.

\begin{lemma}\label{lem:dynkin}
Let $x\in\RR^d$ and let $g\colon\RR^d\to\RR$ be continuous.
If $a>0$, assume also that $g$ is differentiable at $x$.
For $\beta>0$ set
\[
 \Phi(s)=e^{-s}-1+s,\qquad
 F_x(y)=\Phi\bigl(\beta(g(y)-g(x))\bigr).
\]
Then
\begin{equation}\label{eq:dynkin-corr}
 \liminf_{\rho\downarrow0}
 \frac{\EE^x F_x(X_{\tau_\rho})}{\EE^x\tau_\rho}
 \ge a\beta^2|\nabla g(x)|^2
 +\int_{\RR^d}F_x(x+z)\nu(dz),
\end{equation}
where the first term on the right is omitted if $a=0$.
Both sides are understood in $[0,\infty]$.
\end{lemma}
\begin{proof}
For each $\varphi\in C_c^\infty(\RR^d)$, Dynkin's formula
and continuity of $\LL\varphi$ imply
\begin{equation}\label{eq:test-generator}
 \lim_{\rho\downarrow0}\cA_\rho\varphi(x)=\LL\varphi(x).
\end{equation}

We first observe that for every continuous $F\ge0$ with $F(x)=0$,
\begin{equation}\label{eq:dynkin-jumps}
 \liminf_{\rho\downarrow0}
 \frac{\EE^x F(X_{\tau_\rho})}{\EE^x\tau_\rho}
 \ge\int_{\RR^d}F(x+z)\nu(dz).
\end{equation}
Indeed, take $\varphi\in C_c^\infty(\RR^d\setminus\{x\})$
with $0\le\varphi\le F$. By \eqref{eq:test-generator},
\[
 \liminf_{\rho\downarrow0}
 \frac{\EE^x F(X_{\tau_\rho})}{\EE^x\tau_\rho}
 \ge\LL\varphi(x)=\int_{\RR^d}\varphi(x+z)\nu(dz).
\]
Approximation from below gives \eqref{eq:dynkin-jumps}.

For $a=0$, \eqref{eq:dynkin-corr} follows by taking $F=F_x$.

Suppose that $a>0$ and put $p=\nabla g(x)$. Differentiability of $g$
and the expansion $\Phi(s)=s^2/2+o(s^2)$ yield
\[
 F_x(x+z)=\tfrac12\beta^2(p\cdot z)^2+o(|z|^2),
 \qquad z\to0.
\]
Fix $\eta>0$ and choose $r>0$ so small that
\[
 F_x(x+z)\ge\tfrac12\beta^2(p\cdot z)^2-\eta|z|^2,
 \qquad |z|<r.
\]
Choose $\chi\in C_c^\infty(B_r)$ with $0\le\chi\le1$ and
$\chi=1$ near $0$, and set
\[
 \varphi_0(x+z)=\chi(z)
 \left[\tfrac12\beta^2(p\cdot z)^2-\eta|z|^2\right].
\]
Then $\varphi_0\le F_x$, $\varphi_0(x)=0$,
$\nabla\varphi_0(x)=0$, and
\[
 \Delta\varphi_0(x)=\beta^2|p|^2-2d\eta.
\]

Applying \eqref{eq:dynkin-jumps} to $F_x-\varphi_0$
and using \eqref{eq:test-generator}, we obtain
\begin{align*}
 \liminf_{\rho\downarrow0}
 \frac{\EE^x F_x(X_{\tau_\rho})}{\EE^x\tau_\rho}
 &\ge\LL\varphi_0(x)\\
 &\quad+\int_{\RR^d}(F_x-\varphi_0)(x+z)\nu(dz)\\
 &=a(\beta^2|p|^2-2d\eta)\\
 &\quad+\int_{\RR^d}F_x(x+z)\nu(dz).
\end{align*}
Letting $\eta\downarrow0$ proves \eqref{eq:dynkin-corr}.
\end{proof}

Combining Lemmas~\ref{lem:energy} and~\ref{lem:dynkin},
we construct a barrier near the boundary of the ball.

\begin{proposition}\label{prop:barrier}
There exist $\lambda>1$, $\varepsilon>0$ and $\kappa_d>0$,
depending only on $d$, such that
\begin{equation}\label{eq:barrier-def}
 \mathfrak b_R(x)=1-\exp\left(-\lambda\frac{g_R(x)}{V(R)}\right)
\end{equation}
satisfies
\begin{equation}\label{eq:super}
 \limsup_{\rho\downarrow0}\cA_\rho\mathfrak b_R(x)\le-\frac{\kappa_d}{V(R)^2},
 \qquad 0<\frac{V(|x|-R)}{V(R)}<\varepsilon,
\end{equation}
for every $R>0$.
\end{proposition}
\begin{proof}
Put $\delta=|x|-R$ and suppose that $0<\delta<R/4$.
By \cite[(3.4) and Lemma~3.5]{MR3350043},
$\EE^x g_R(X_{\tau_\rho})<\infty$ for every $\rho>0$.
Since $0\le\mathfrak b_R\le1$, all terms in the following identity are finite.
With $\beta=\lambda/V(R)$ and $\Phi(s)=e^{-s}-1+s$ we have
\begin{equation}\label{eq:chain-dynkin}
 \cA_\rho\mathfrak b_R(x)=e^{-\beta g_R(x)}
 \left[
 \beta\cA_\rho g_R(x)
 -\frac{\EE^x\Phi(\beta[g_R(X_{\tau_\rho})-g_R(x)])}
 {\EE^x\tau_\rho}
 \right].
\end{equation}
No second derivative of $V$ is needed.

As shown in Subsection~\ref{subsec:exit_multi},
condition $(H^*)$ of \cite{MR3350043} holds with constant $5$. We may
therefore apply
\cite[Lemma~3.9, equation~(3.16)]{MR3350043}\footnote{%
In the notation of \cite[Lemma~3.9]{MR3350043}, the set $F$
following (3.17) should read $B(-x_0/2,r/2)\cap\{y_d<r/2\}$.
For the third integral in the proof of (3.15), put
$\rho=|\widetilde y|$. On $B_{r/2}\setminus F$, $R(y)$ vanishes
unless $-\rho^2/r<y_d\le 2\rho^2/r$ and is bounded by $V(\rho^2/r)$.
The required estimate follows from
\cite[Proposition~3.6]{MR3350043}.} to obtain
\begin{equation}\label{eq:Ag}
 \limsup_{\rho\downarrow0}\cA_\rho g_R(x)
 \le \frac{5C_6(d)}{V(R)},
 \qquad 0<|x|-R<R/4.
\end{equation}
If $a>0$, recall that $g_R$ is differentiable at $x$.
Since $\Phi(u)\ge (u_-)^2/2$ for every $u\in\RR$,
Lemma~\ref{lem:dynkin} gives
\begin{equation}\label{eq:Phi-energy}
\begin{aligned}
 &\liminf_{\rho\downarrow0}
 \frac{\EE^x\Phi(\beta[g_R(X_{\tau_\rho})-g_R(x)])}
      {\EE^x\tau_\rho}\\
 &\quad\ge a\beta^2|\nabla g_R(x)|^2
 +\frac{\beta^2}{2}\int_{\RR^d}
 \big(g_R(x)-g_R(x+z)\big)_+^2\,\nu(dz)\\
 &\quad\ge\frac{\beta^2}{2}Q_R(x).
\end{aligned}
\end{equation}
Combining \eqref{eq:chain-dynkin}, \eqref{eq:Ag}
and \eqref{eq:Phi-energy}, we obtain
\begin{equation}\label{eq:Ah-est}
 \limsup_{\rho\downarrow0}\cA_\rho\mathfrak b_R(x)
 \le \frac{\lambda e^{-\beta g_R(x)}}{V(R)^2}
 \left[5C_6(d)-\frac{\lambda}{2}Q_R(x)\right].
\end{equation}

Let $c_0$ and $\varepsilon_0$ be as in the proof of
Lemma~\ref{lem:energy}. Choose
\[
 \lambda>\max\{1,10C_6(d)/c_0\}
 \qquad\text{and put}\qquad \varepsilon=\varepsilon_0.
\]
If $0<V(\delta)/V(R)<\varepsilon$, then $\delta<R/4$ since
$\varepsilon_0<1/4$ and $V(R/4)\ge V(R)/4$.
Thus \eqref{eq:Ah-est} applies and Lemma~\ref{lem:energy}
gives $Q_R(x)\ge c_0$. Since $e^{-\beta g_R(x)}\ge
e^{-\lambda\varepsilon}$, we obtain \eqref{eq:super} with
\[
 \kappa_d=\lambda e^{-\lambda\varepsilon}
 \left(\frac{\lambda c_0}{2}-5C_6(d)\right)>0.
\]
\end{proof}

The barrier is used in the proof of Theorem~\ref{th:exit-domain}.

\subsection{Survival estimates for sub-Markov semigroups}

\begin{lemma}\label{lem:survival-iteration}
Let $(P_t)_{t\ge0}$ be a sub-Markov semigroup
on a measurable space $E$ and put $S_t=P_t\1$.
Fix $s>0$.
\begin{enumerate}
\item[\textup{(i)}]
Let $a>0$ and $\rho\in(0,1)$.
If $S_a(x)\le\rho$ for every $x\in E$, then
\[
    S_t(x)\le\rho^{\lfloor(t-s)/a\rfloor}S_s(x),
    \qquad t\ge s,\quad x\in E.
\]

\item[\textup{(ii)}]
Let $q\in(0,1)$. If $S_{2s}(x)\ge qS_s(x)$
for every $x\in E$, then
\[
    S_t(x)\ge q^{t/s}S_{t\wedge s}(x),
    \qquad t>0,\quad x\in E.
\]
\end{enumerate}
\end{lemma}
\begin{proof}
Since $S_{u+v}=P_uS_v\le P_u\1=S_u$, $S_t$ is nonincreasing in $t$.
For (i), $S_{u+a}=P_uS_a\le\rho S_u$ for $u\ge0$.
Hence, with $k=\lfloor(t-s)/a\rfloor$,
$S_t\le S_{s+ka}\le\rho^kS_s$.

Under the assumption of (ii), for $u\ge s$,
\[
 S_{u+s}=P_{u-s}S_{2s}\ge qP_{u-s}S_s=qS_u.
\]
For $t\ge s$, taking $n=\lceil t/s\rceil$ we get
$S_t\ge S_{ns}\ge q^{n-1}S_s\ge q^{t/s}S_s$.
For $0<t<s$ the assertion is immediate.
\end{proof}

\bigskip
\noindent\begin{minipage}{\linewidth}
\raggedright
{\small\itshape Faculty of Pure and Applied Mathematics}\\[-0.15em]
{\small\itshape Wroc\l{}aw University of Science and Technology}\\[-0.15em]
{\small Wyb. Wyspia\'nskiego 27, 50-370 Wroc\l{}aw, Poland}\\[0.45em]
\footnotesize
\href{mailto:krzysztof.bogdan@pwr.edu.pl}{krzysztof.bogdan@pwr.edu.pl}\\
\href{mailto:tomasz.grzywny@pwr.edu.pl}{tomasz.grzywny@pwr.edu.pl}\\
\href{mailto:michal.ryznar@pwr.edu.pl}{michal.ryznar@pwr.edu.pl}
\end{minipage}
\end{document}